\documentclass[APA,Times1COL]{WileyNJD-v5}
\usepackage{subcaption}
\usepackage{mathrsfs}
\usepackage{algorithm}
\usepackage{algpseudocode}
\usepackage[section]{placeins}
\graphicspath{{figures/}}
\hypersetup{hidelinks}
\historydates{}
\doiheadtext{}
\articletype{Research Article}
\startpage{1}
\renewcommand{\printjnlcitation}{}

\begin{document}
\title{A Multi-Motif Spectral Goodness-of-Fit Test for Robust Community Detection in Stochastic Block Models}
\author[1]{Hongliu He}
\author[1]{Jiang Hu}
\author[1]{Zhidong Bai}
\authormark{He \textsc{et al.}}
\titlemark{A Multi-Motif Spectral Goodness-of-Fit Test}
\address[1]{\orgdiv{KLASMOE and School of Mathematics \& Statistics}, \orgname{Northeast Normal University}, \orgaddress{5268 Renmin Street, Changchun, 130024, Jilin, China}}
\corres{Zhidong Bai, \email{baizd@nenu.edu.cn}. Contributing authors: \email{hehongliu116@nenu.edu.cn} and \email{huj156@nenu.edu.cn}.}

\abstract[Abstract]{Community detection in networks is a fundamental task with broad applications. The Stochastic Block Model (SBM) and its degree-corrected extension (DCSBM) are cornerstone frameworks for this task, yet determining the true number of communities remains a key challenge. Existing spectral goodness-of-fit tests, often sensitive to a single type of cyclic motif (e.g., triangles, hexagons), may exhibit unstable performance under diverse network conditions. To enhance robustness, we propose a novel test statistic based on linear spectral statistics of the normalized adjacency matrix. This statistic is uniquely designed to leverage the collective strength of multiple cyclic motifs-triangles, pentagons, and hexagons-by combining specific matrix traces. Under the null hypothesis, the statistic is proven to converge asymptotically to a standard normal distribution. Numerical simulations demonstrate its superior statistical power, showing significant improvements over existing methods, especially in scenarios with low community separability. Applications to real-world datasets further confirm the method's practical effectiveness.}
\maketitle
\thispagestyle{headings}

\section{Introduction}\label{sec1}
Network-structured data is pervasive across various disciplines, such as protein interaction networks, social networks, and citation networks (e.g., Manipur and Giordano, \citeyearNP{Manipur2021}; Manshaei et al., \citeyearNP{Manshaei2008}; Su, Xue, and Liu, \citeyearNP{SuX2022}). Such data inherently capture complex relational patterns, where nodes represent entities - such as individuals, proteins, academic publications (Jalan and Bandyopadhyay, \citeyearNP{Jalan2007}; Pontes et al., \citeyearNP{Pontes2015}) - and edges denote their interactions or dependencies, including social connections, biochemical interactions and citation relationships (Bedi and Sharma, \citeyearNP{Bedi2016}; Ji and Jin, \citeyearNP{JiP2016}; Ji et al., \citeyearNP{JiP2022}; Newman, \citeyearNP{Newman2006PRE}).
The Stochastic Block Model
(SBM) was first proposed by Holland et al. (\citeyearNP{Holland1983}) in 1983 to detect community networks. It has since become a foundational model for community detection in subsequent developments. Many 
articles in different fields have demonstrated its effectiveness.
In practice, nodes within a network often exhibit degree heterogeneity, manifested as differing node degrees (where degree equals the number of connections linked to a node). The Degree-Corrected Stochastic Block Model (DCSBM) (Karrer and Newman, \citeyearNP{Karrer2011}) effectively addresses this issue by incorporating a degree correction parameter into the SBM framework. We provide  a concise overview of the SBM and DCSBM in section \ref{sec:2-1}.\par

Over the past decade or so, a wide range of methods have been developed to address community detection--that is, the recovery of the ground-truth community labels of each community member. This includes spectral clustering methods (Gao et al., \citeyearNP{Gao2017}; Jin,\citeyearNP{Jin2015}; Lei and Rinaldo, \citeyearNP{Lei2015}; Fu and Hu, \citeyearNP{FuK2023}; Ma et al.,\citeyearNP{Ma2018}; Rohe, \citeyearNP{Rohe2011}), likelihood ratio methods (Amini et al., \citeyearNP{Amini2013}; Bickel et al., \citeyearNP{BickelP2013}; Bickel and Chen, \citeyearNP{Bickel2009}; Newman and Leicht, \citeyearNP{Newman2007}; Wang et al., \citeyearNP{WangJ2023}), and modularity maximization methods (Newman, \citeyearNP{Newman2006PNAS}), among others. However, the number of communities often remains unknown, requiring the adoption of various strategies for its estimation, such as likelihood methods (Hu et al., \citeyearNP{HuJ2020}), random matrix methods (Chen and Hu, \citeyearNP{ChenD2025}; Dong et al., \citeyearNP{Dong2020}; Wu and Hu, \citeyearNP{WuQ2024}), network cross-validation methods (Chen and Lei, \citeyearNP{ChenK2018}; Li et al., \citeyearNP{Li2020}), and spectral methods (Le and Levina, \citeyearNP{Le2022}). This paper focuses on determining the actual number of communities.
\par In this paper, we propose a novel goodness-of-fit test based on spectral and cyclic motifs. Compared to existing methods (Chen and Hu, \citeyearNP{ChenD2025}; Wu and Hu, \citeyearNP{WuQ2024}), the proposed test statistic demonstrates enhanced statistical power and improved robustness. The simulation experiments in Section \ref{sec:4} further demonstrate that the proposed method consistently exhibits higher statistical power in detecting the true number of communities across multiple diverse scenarios.

The remainder of this paper is organized as follows. Section~\ref{sec:2} defines our test problem and illustrates motivation of the proposed test statistic. Section~\ref{sec:3} introduces the novel test statistic in detail and derives its asymptotic null distribution. The superior statistical power of the proposed test statistic is demonstrated through simulation experiments in Section~\ref{sec:4}. The real-world data application is shown in Section~\ref{sec:5}. Pertinent discussions are presented in Section~\ref{sec:6}. Finally, the technical proofs are provided in Appendix~\ref{AppendixA}--\ref{AppendixC}.
\section{The Problem and Motivation} \label{sec:2}
\subsection{The problem}\label{sec:2-1}
Consider an undirected network G(V, E) with $n$ nodes, where each node corresponds to a member in the network. Assume that the true number of communities is $K$. The adjacency matrix A is defined as an $n \times n$ symmetric matrix, and the matrix element $A_{ij} $ represents the edge between node $i$ and node $j$. Specifically, $A_{ij}=1$ indicates the presence of an edge between node $i$ and node $j$, whereas $A_{ij}=0$ indicates the absence of such a connection. The adjacency matrix $A$ captures the connectivity between all pairs of nodes in the graph. Under the SBM, $A_{ij}$ is an independent random variable following a Bernoulli distribution, as defined below:
\[P(A_{ij}=1)=p=B_{g_{i}g_{j}},\]
where $B=[B_{kl}]$ is a $K \times K$ symmetric matrix and $g_i$ denotes the class label of the $i$th node. Additionally, it is important to note that in the assumption of the SBM, there is no self-loop in the network, i.e., the diagonal entries of the adjacency matrix $A_{ii}=0$.\par 
In real-world community networks, some nodes are more active and tend to connect with a greater number of nodes, thereby introducing degree heterogeneity among nodes. The DCSBM extend the SBM by explicitly incorporating the degree correction parameter $\theta$ to address degree heterogeneity. The connection probability  between any two nodes $i$ and $j$ is given by: \[P(A_{ij}=1)=B_{g_{i}g_{j}}\theta_i\theta_j.\]
The following hypothesis testing framework is designed to test whether the true number of communities is $K_0$:
\begin{equation}
	H_0:K=K_0\quad VS  \quad H_1:K>K_0 \label{1}
\end{equation}
Then, the normalized adjacency matrix $A$ is defined as follow:
\begin{equation}
	A_{ij}^{*} = \left\{
	\begin{array}{ll}
		\dfrac{A_{ij} - p}{\sqrt{np(1-p)}}, & i \neq j, \\
		Z_{ii}, & i = j. 
	\end{array}
	\right.  \label{2}
\end{equation}
Since there are no self-loops, we have,
\[\mathbf{P}\left(Z_{ii} = -\dfrac{1}{\sqrt{n}}\right) = \mathbf{P}\left(Z_{ii} = \dfrac{1}{\sqrt{n}}\right) = \dfrac{1}{2}. \] 
It is straightforward to verify that matrix $A^{*}$ satisfies $\mathbf{E}(A_{ij}^{*} )=0$ and $\mathbf{E} \left| A_{ij}^{*} \right|^{2} = \frac{1}{n} $, thereby constituting a Wigner matrix. Given $P_{ij}=B_{g_{i}g_{j}}$, the simplified normalized adjacency matrix $\widetilde{A}_{ij}$ is obtained as follows:
\begin{equation}
	\widetilde{A}_{ij} = \left\{
	\begin{array}{cc}
		\dfrac{A_{ij} - P_{ij}}{\sqrt{n P_{ij}(1 - P_{ij})}} & i \neq j, \\
		0 & i = j.
	\end{array}
	\right.\label{3}
\end{equation}
Matrix $\widetilde{A}_{ij}$ is a generalized Wigner matrix according  to Wang and Yao (\citeyearNP{Wang2021b}).

\subsection{Motivation}\label{sec:2-2}
\subsubsection{Limitations of existing methods: The reliance on a single cyclic motif}\label{sec:2-2-1}
Linear Spectral Statistics (LSS) based on random matrix theory have become powerful tools for goodness-of-fit tests in community detection. Dong et.al. (\citeyearNP{Dong2020}) proposed linear spectral statistic $T_{Dong}$ based on random matrix theory. 
\begin{equation}
	T_{Dong} = \frac{1}{\sqrt{15}} \operatorname{tr} \left( A^{*3} \right).
	\label{4}
\end{equation}
Building upon this, Wu and Hu (\citeyearNP{WuQ2024}) generalized the requisite conditions to account for inhomogeneity of the fourth moments using Wang and Yao (\citeyearNP{Wang2021b})'s framework, subsequently introducing the statistic $T_{Wu}$. 
\begin{equation}
	T_{Wu} = \frac{1}{\sqrt{6}} \operatorname{tr}\left( \tilde{A}^{3} \right).
	\label{5}
\end{equation}
From Section \ref{sec:2-2-3} we know that $T_{Wu}$ are inherently highly sensitive to triangles (3-cycles).
Motivated by the stronger statistical power of even-powered matrix traces compared to odd-powered ones, Chen and Hu (\citeyearNP{ChenD2025}) proposed the statistic $T_{Chen}$, based on an even-powered trace. 
\begin{equation}
	T_{Chen} = \frac{1}{\sqrt{12}} \left[ \operatorname{tr} \left( \left( \tilde{A}^{3} - 3\tilde{A} \right)^{2} \right) - 2n - 1 \right]. \label{6}
\end{equation}\par
Actually, the analysis in Section \ref{sec:2-2-3} shows that $T_{Chen}$ achieves higher performance by being sensitive to 6-cycles.
However, these methods share a common limitation: their designs are sensitive to only a single, specific type of cyclic motif. According to Wang and Yao (\citeyearNP{Wang2021b}), the Chebyshev coefficients $\tau_{l}(f)$ establish a connection between the Linear Spectral Statistics (LSS) and cyclic motifs of specific length $l$ ($l$-cycles) in the graph through the orthogonal expansion of eigenvalue points. The $\tau_{l}(f)$ determines the degree of contribution of $l$-cycles to the variance of the LSS. When $\tau_{l}(f) \neq 0$, the LSS is sensitive to $l$-cycles; conversely, if $\tau_{l}(f) = 0$, the LSS is insensitive to $l$-cycles. This implies that their performance heavily relies on a strong assumption: that the single motif they are sensitive to is always dominant within communities and effective for distinguishing communities in the networks where they are applied. Once this assumption is violated, their testing power can drop significantly.
 
 \subsubsection{Key insight: The abundance of cyclic motifs varies with network structure}\label{sec:2-2-2}
 The strong assumption above often fails in real-world complex networks. We observe that the relative abundance of cyclic motifs within communities is highly dependent on the fundamental network structure, such as intra-community connection density, inter-community separability, and network scale. Meanwhile, following the insight of Jin et al. (\citeyearNP{Jin2018}) and  Jin et al. (\citeyearNP{Jin2023}), we note that in both SBM and DCSBM, multiple types of l-cycles exist within individual communities, while inter-community l-cycles are relatively scarce.
  
\begin{figure}[htbp]
  	\centering
  	\begin{subfigure}[b]{0.47\textwidth}
  		\centering
  		\includegraphics[width=\textwidth]{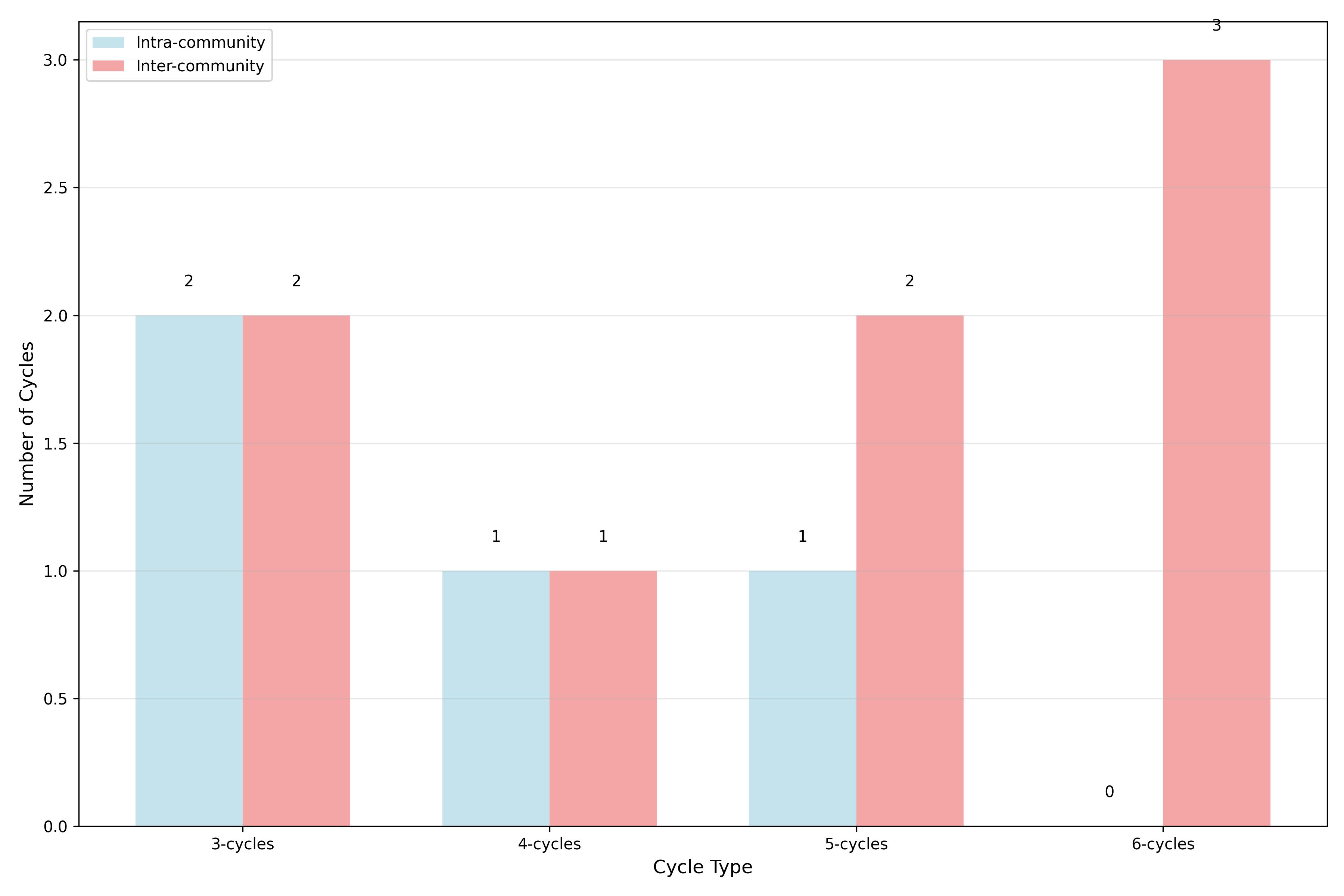}
  		\caption{Comparison of Intra-community versus Inter-community cyclic motif counts in the first community network.}
  		\label{fig:sub1}
  	\end{subfigure}
  	\hfill
  	\begin{subfigure}[b]{0.47\textwidth}
  		\centering
  		\includegraphics[width=\textwidth]{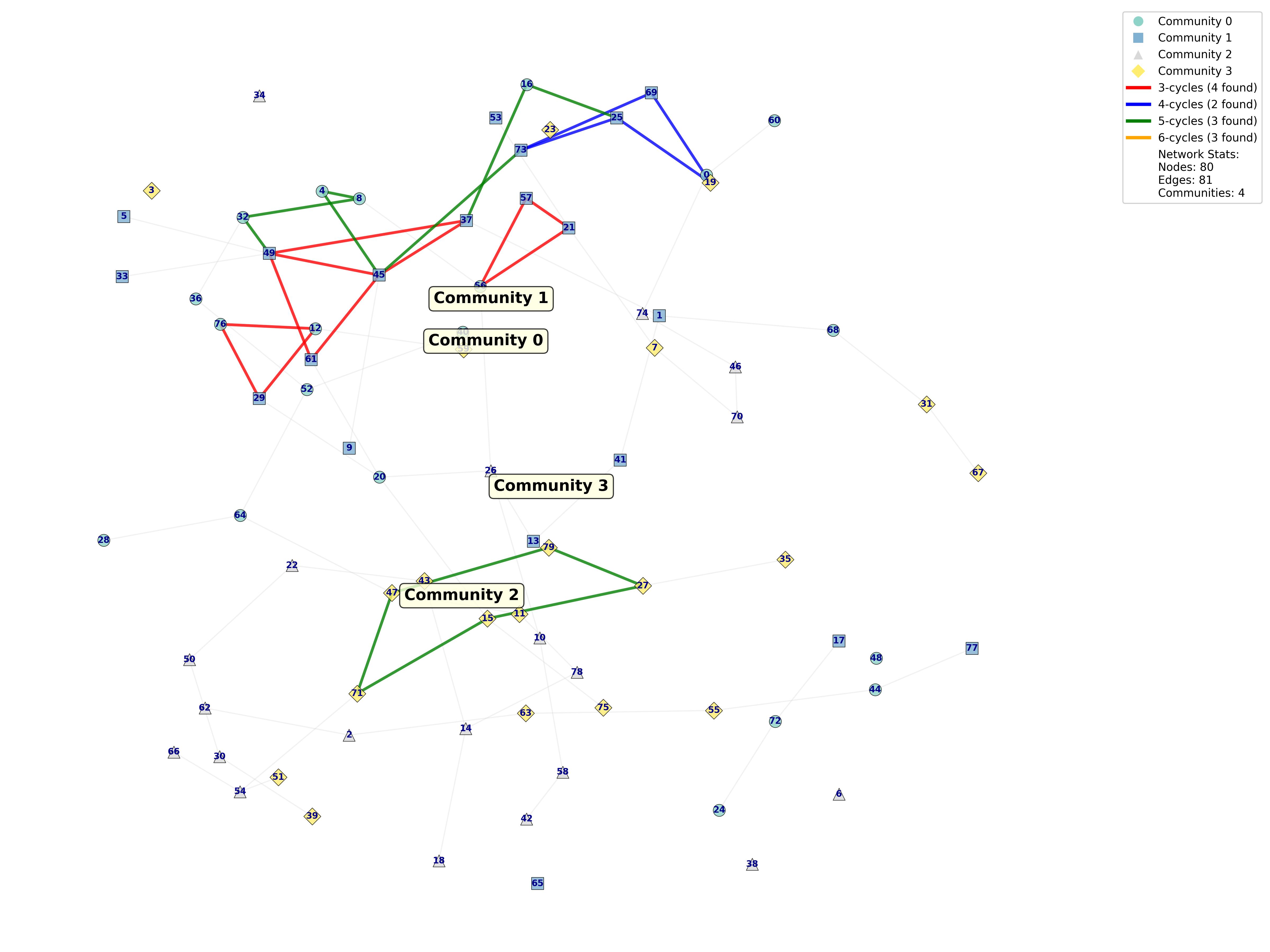}
  		\caption{Community network structure visualization of the first community network.}
  		\label{fig:sub2}
  	\end{subfigure}
  	
  	\vspace{0.5cm} 
  	
  	\begin{subfigure}[b]{0.47\textwidth}
  		\centering
  		\includegraphics[width=\textwidth]{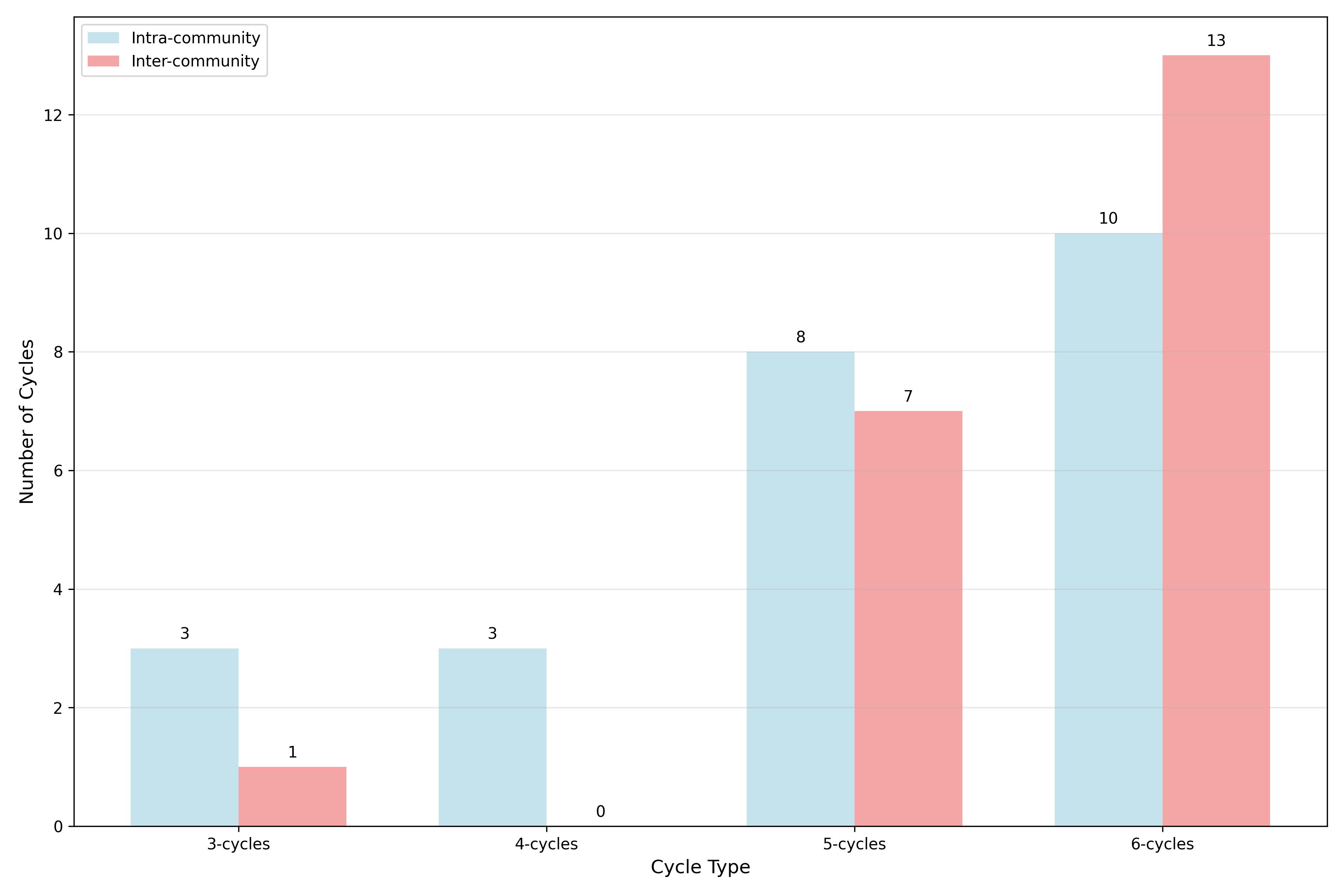}
  		\caption{Comparison of Intra-community versus Inter-community cyclic motif counts in the second community network.}
  		\label{fig:sub3}
  	\end{subfigure}
  	\hfill
  	\begin{subfigure}[b]{0.47\textwidth}
  		\centering
  		\includegraphics[width=\textwidth]{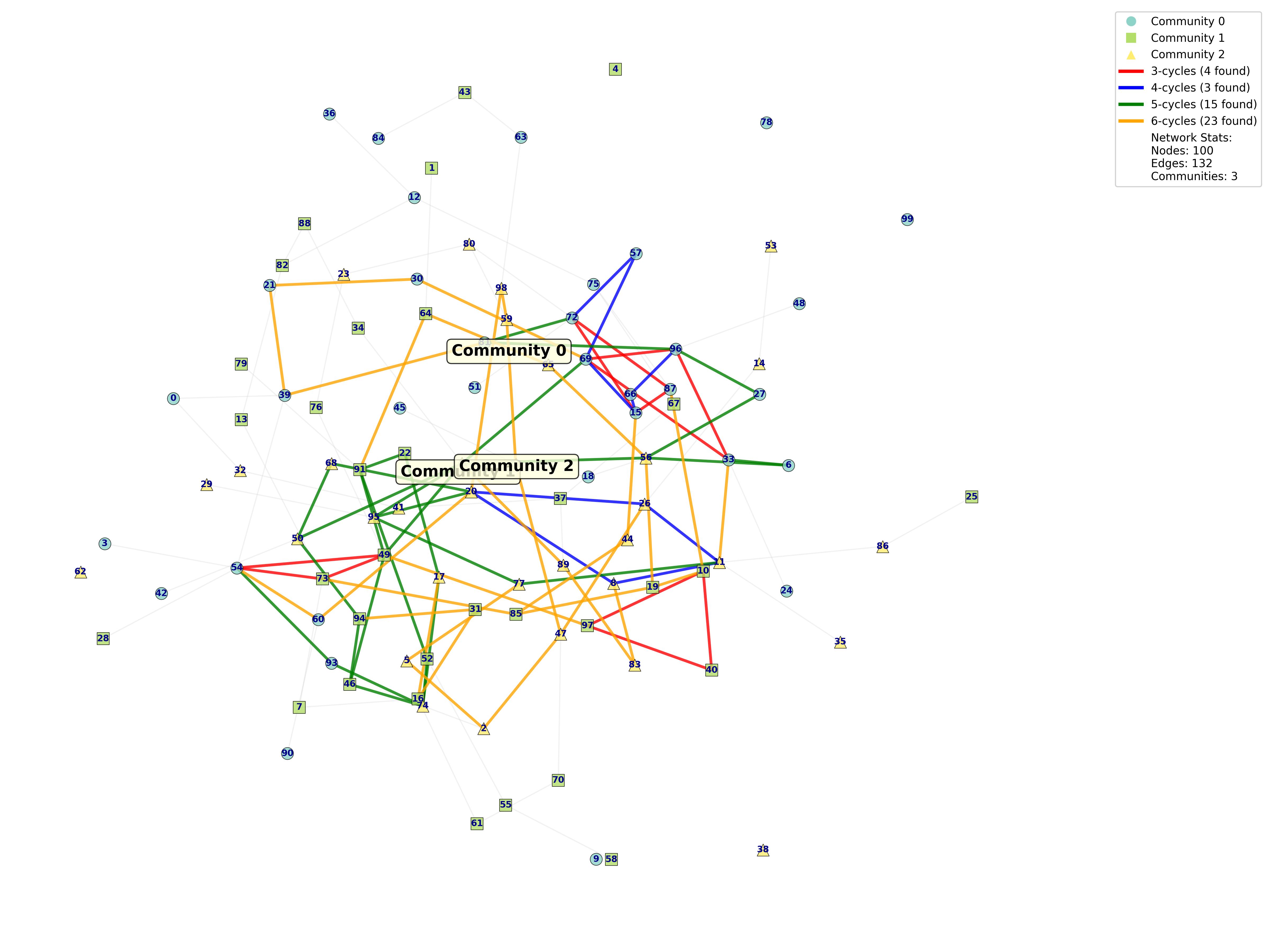}
  		\caption{Community network structure visualization of the second community network.}
  		\label{fig:sub4}
  	\end{subfigure}
  	
  	\caption{Comparison of Intra-community and Inter-community cyclic motif counts and corresponding community network structures.}
  	\label{fig:four_images}
  \end{figure}

  To more intuitively illustrate the motivation of this study, we constructed two community networks with distinct topological structures, as shown in Figure \ref{fig:four_images}. Both networks comprise three communities, with an intra-community connection probability of 0.06 and an inter-community connection probability of 0.015. The second network has a higher node count than the first. From Figure \ref{fig:sub1}, it can be observed that in the smaller community network, the number of intra-community 3-cycles is the highest, followed by 4-cycles and 5-cycles, while 6-cycles are absent. In contrast, Figure \ref{fig:sub3} reveals that in the larger network, the number of intra-community 6-cycles is the highest, followed by 5-cycles, with 3-cycles and 4-cycles being the least numerous. This contrast reveals a critical issue: a method sensitive only to triangles (like $T_{Wu}$) might perform well in the first network but fail in the second; conversely, a method sensitive only to hexagons (like $T_{Chen}$) would face the opposite problem. This simple example clearly demonstrates that a statistical test which is sensitive to only a single type of cyclic motif is unlikely to achieve robust performance. In the DCSBM, high-degree nodes, owing to their extensive connectivity, can serve as bridges between communities. This bridging effect may substantially increase the number of inter-community hexagons (or higher-order cycles), thereby significantly reducing the test power.
\subsubsection{Our Solution: Constructing a Robust Statistic Sensitive to Multiple Motifs}\label{sec:2-2-3}
  Based on the above analysis, we conclude that a robust test statistic must be able to capture multiple types of cyclic motifs simultaneously, thereby adapting to the dynamic changes in the dominant motifs under different network structures. It should extract information from the abundant 3-cycles when intra-community connections are sparse, and utilize the stronger signals provided by 5-cycles and 6-cycles when connections are dense. Next, following this line of reasoning, we proceed to construct the LSS for 3-cycles (triangles) as follows:
  \begin{equation*}
  	T_{3-cycles}=\operatorname{tr}(\tilde{A}^3-3\tilde{A}).
  \end{equation*}
  It can be calculated that its corresponding Chebyshev coefficient satisfies $\tau_{3}(f)=1$, while all other $\tau_{l}(f)=0$. This indicates specific sensitivity to 3-cycles, a property that can facilitate community detection by exploiting the typical abundance of such motifs within communities. 
  
  For the 4-cycles (quadrilaterals), the corresponding coefficient $\tau_{4}(f)$ is closely associated with the fourth moment $L$, which is inherently difficult to predict. The estimation of parameter $L$, such as maximum likelihood methods, often leads to significant errors. consequently, 4-cycles must be excluded from the proposed statistic. 
  
  For the 5-cycles (Pentagons), we begin by computing the Chebyshev coefficients $\tau_{l<6}(f)$ for the linear spectral statistic $\operatorname{tr}(\tilde{A}^5)$, which yields:
  $\tau_1(f) = 10,\tau_3(f) = 5,\tau_5(f) = 1.$
  To eliminate contributions from all lower-order cycles ($l < 5$), we construct a modified statistic by subtracting $5\tilde{A}^3$ and adding $5\tilde{A}$, resulting in:
  \begin{equation*}
  	T_{5-cycles}= \operatorname{tr}(\tilde{A}^5-5\tilde{A}^3+5\tilde{A}).
  \end{equation*} 
  For this modified statistic, all Chebyshev coefficients satisfy $\tau_{l<5}(f) = 0$, confirming its specificity to 5-cycles. 
  
  Then, for the 6-cycles (Hexagons), we use the same approach to construct the LSS. Finally, we derived a functional form as follows:
  \[T_{6-cycles}=\operatorname{tr}(\tilde{A}^6-6\tilde{A}^4+9\tilde{A}^2).\]
   $T_{6-cycles}$ yields $\tau_{6}(f)=1$ and all other $\tau_{l<6}(f)=0$. Notably, we discovered that this formulation is identical to the statistic $T_{Chen}$.

Clearly, relying exclusively on a single type of cyclic motifs, such as triangles, pentagons, or hexagons, can be biased. Considering multiple cyclic motifs significantly improves the performance of community detection across diverse network scenarios. Accordingly, by integrating sensitivity to 3-cycles, 5-cycles, and 6-cycles (i.e., $\tau_1(f)=0$, $\tau_2(f)=0$, $\tau_3(f)=1$, $\tau_4(f)=0$, $\tau_5(f)=1$, $\tau_6(f)=1$), we construct a novel robust statistic:
\[
  T=\operatorname{tr}(\tilde{A}^6+\tilde{A}^5-6\tilde{A}^4-4\tilde{A}^3+9\tilde{A}^2+2\tilde{A}).
\]
In fact, our initial idea was to construct the proposed LSS, $T_{3,6-cycles}$ by selecting the high-order cyclic subgraph 6-cycles and the low-order cyclic subgraph 3-cycles.
\[
  T_{3,6-cycles}=\operatorname{tr}(\tilde{A}^6-6\tilde{A}^4+9\tilde{A}^2+\tilde{A}^3-3\tilde{A})
\]
Then, based on Theorem 2.1 of Wang and Yao (\citeyearNP{Wang2021b}), the mean and variance of $T$, $T_{3,6-cycles}$ are calculated, and the test statistic is given as follows:
\begin{equation}
	T_{3,6-cycles} = \frac{1}{\sqrt{18}} \left[ \operatorname{tr}(\tilde{A}^6-6\tilde{A}^4+9\tilde{A}^2+\tilde{A}^3-3\tilde{A}) - 2n - 1 \right].
	\label{eq:two-motif-test}
\end{equation}
\begin{equation}
	T = \frac{1}{\sqrt{28}} \left[ \operatorname{tr}(\tilde{A}^6+\tilde{A}^5-6\tilde{A}^4-4\tilde{A}^3+9\tilde{A}^2+2\tilde{A}) - 2n - 1 \right].
	\label{eq:three-motif-test}
\end{equation}
Next, by varying the difference between intra- and inter-community edge probabilities, we designed three simulation experiments under different setting. Parameter setting I is defind as: $B=0.02[2+3*\mathbf{1}(k=l)]$; the true number of communities $K\in \{3,4,5,6,7\}$; the community network size $n=100K$ and the number of independent simulation replication 1000. Each node is assigned to any community with a probability of $\frac{1}{K}$. In Parameter Settings II and III, the value of $B$ is altered to $0.03[2+3*\mathbf{1}(k=l)]$ and $0.04[2+3*\mathbf{1}(k=l)]$, respectively.  All other experimental parameters and conditions are held constant.
 
 Tables \ref{tab:1}-\ref{tab:3} present the empirical power of the four test statistics under different connection probabilities. It can be observed that $T_{3,6-cycles}$ achieves better performance than $T_{Wu}$ and $T_{Chen}$ in the vast majority of cases. Furthermore, $T$ demonstrates further improvement over $T_{3,6-cycles}$ on this basis. This improvement arises because $T$ incorporates information from more categories of cyclic motifs (three types) compared to the other three statistics, allowing it to enhance power more effectively. Accordingly, in subsequent analyses, we adopt the better-performing statistic $T$ carry out testing.
 \begin{table}[htbp]
 	\centering
 	\caption{Simulation results of the test methods under Parameter Setting I.}
 	\label{tab:1}
 	\setlength{\tabcolsep}{3pt}\small 
 	\begin{tabular}{cccccccc}
 		\toprule
 		&  & \multicolumn{3}{c}{${T}$} & \multicolumn{3}{c}{$T_{3,6-cycles}$}  \\
 		\cmidrule(lr){3-5} \cmidrule(lr){6-8} 
 		& $K $ & $K_{0}=K-2$ & $K_{0}=K-1$ & $K_{0}=K$
 	           & $K_{0}=K-2$ & $K_{0}=K-1$ & $K_{0}=K$
 		      \\
 		      
 		\midrule
 		
 		& $K = 3$ & \textbf{1} & \textbf{0.61} & 0.05 & 0.97 & 0.48 & 0.04 \\
 		\multirow{1}{*}{$n=100K$}
 		& $K = 4$ &\textbf{0.93} & \textbf{0.32} & 0.06 & 0.81 & 0.28 & 0.05 \\
 		\multirow{1}{*}{$B_{kk}=0.1$}
 		& $K = 5$ & \textbf{0.45} & 0.1 & 0.06 & 0.38 & \textbf{0.14} & 0.05 \\
 		\multirow{1}{*}{$B_{kl}=0.04$}
 		& $K = 6$ & \textbf{0.32} & \textbf{0.14} & 0.06 & 0.28& 0.1 & 0.05\\
 		& $K = 7$ & \textbf{0.31} & \textbf{0.12} & 0.05 & 0.2 & 0.07 & 0.06 \\
 		\midrule
 		&  & \multicolumn{3}{c}{$T_{Chen}$}& \multicolumn{3}{c}{$T_{Wu}$} \\
 		\cmidrule(lr){3-5} \cmidrule(lr){6-8} 
 		& $K $ & $K_{0}=K-2$ & $K_{0}=K-1$ & $K_{0}=K$
 		& $K_{0}=K-2$ & $K_{0}=K-1$ & $K_{0}=K$
 		\\
 		
 		\midrule
 		
 		& $K = 3$ & 0.92 & 0.29 & 0.04 & 0.78 & 0.31 & 0.06\\
 		& $K = 4$ & 0.49 & 0.17 & 0.05 & 0.42 & 0.08 & 0.07 \\
 		& $K = 5$ & 0.2 & 0.03 & 0.06 & 0.3 & 0.12 & 0.07 \\
 		& $K = 6$ & 0.12 & 0.03 & 0.06 & 0.24 & 0.1 & 0.07 \\
 		& $K = 7$ & 0.19 & 0.05 & 0.07 & 0.08 & 0.05 & 0.07 \\
 		\bottomrule
 	\end{tabular}
 		\par\smallskip\textbf{Note:} Bold numbers indicate the optimal value among the four statistics.
\end{table}
 
 \begin{table}[htbp]
	\centering
	\caption{Simulation results of the test methods under Parameter Setting II.}
	\label{tab:2}
	\setlength{\tabcolsep}{3pt}\small 
	\begin{tabular}{cccccccc}
		\toprule
		&  & \multicolumn{3}{c}{${T}$} & \multicolumn{3}{c}{$T_{3,6-cycles}$}  \\
		\cmidrule(lr){3-5} \cmidrule(lr){6-8} 
		& $K $ & $K_{0}=K-2$ & $K_{0}=K-1$ & $K_{0}=K$
		& $K_{0}=K-2$ & $K_{0}=K-1$ & $K_{0}=K$
		\\
		
		\midrule
		
		& $K = 3$ & \textbf{1.00} & \textbf{1.00} & 0.05 & \textbf{1.00} & 0.99 & 0.06 \\
		\multirow{1}{*}{$n=100K$}
		& $K = 4$ & \textbf{1} & \textbf{0.88} & 0.04 & \textbf{1.00} & 0.61 & 0.05 \\
		\multirow{1}{*}{$B_{kk}=0.15$}
		& $K = 5$ & \textbf{0.95} & \textbf{0.56} & 0.06& 0.91 & 0.41 & 0.05\\
		\multirow{1}{*}{$B_{kl}=0.06$}
		& $K = 6$ & \textbf{0.83} & \textbf{0.22} & 0.06 & 0.55 & 0.14 & 0.05 \\
		& $K = 7$ & \textbf{0.58} & \textbf{0.21} & 0.05& 0.48 & 0.16 & 0.05\\
		\midrule
		&  & \multicolumn{3}{c}{$T_{Chen}$}& \multicolumn{3}{c}{$T_{Wu}$} \\
		\cmidrule(lr){3-5} \cmidrule(lr){6-8} 
		& $K $ & $K_{0}=K-2$ & $K_{0}=K-1$ & $K_{0}=K$
		& $K_{0}=K-2$ & $K_{0}=K-1$ & $K_{0}=K$
		\\
		
		\midrule
		
		& $K = 3$ & \textbf{1.00} & 0.99 & 0.04 & 0.99& 0.52 & 0.06\\
		& $K = 4$ & 0.99 & 0.65 & 0.05 & 0.88 & 0.35 & 0.05 \\
		& $K = 5$ & 0.71 & 0.27 & 0.06 & 0.62 & 0.17 & 0.05 \\
		& $K = 6$ & 0.42 & 0.12 & 0.06 & 0.46 & 0.16 & 0.05 \\
		& $K = 7$ & 0.25 & 0.09 & 0.05 & 0.3 & 0.13 & 0.04 \\
		\bottomrule
	\end{tabular}
\end{table}

 \begin{table}[htbp]
	\centering
	\caption{Simulation results of the test methods under Parameter Setting III.}
	\label{tab:3}
	\setlength{\tabcolsep}{3pt}\small 
	\begin{tabular}{cccccccc}
		\toprule
		&  & \multicolumn{3}{c}{${T}$} & \multicolumn{3}{c}{$T_{3,6-cycles}$}  \\
		\cmidrule(lr){3-5} \cmidrule(lr){6-8} 
		& $K $ & $K_{0}=K-2$ & $K_{0}=K-1$ & $K_{0}=K$
		& $K_{0}=K-2$ & $K_{0}=K-1$ & $K_{0}=K$
		\\
		
		\midrule
		
		& $K = 3$ & \textbf{1.00} & \textbf{1.00} & 0.06 & \textbf{1.00} & \textbf{1.00} & 0.06 \\
		\multirow{1}{*}{$n=100K$}
		& $K = 4$ & \textbf{1.00} & \textbf{1.00} & 0.05 & \textbf{1.00} & \textbf{1.00} & 0.05\\
		\multirow{1}{*}{$B_{kk}=0.20$}
		& $K = 5$ & \textbf{1.00} & \textbf{0.98} & 0.06& \textbf{1.00} & 0.87 & 0.05\\
		\multirow{1}{*}{$B_{kl}=0.08$}
		& $K = 6$ & \textbf{1.00} & \textbf{0.76} & 0.06& 0.95 & 0.57 & 0.04 \\
		& $K = 7$ & \textbf{0.94} & \textbf{0.5} & 0.05 & 0.84 & 0.35 & 0.06\\
		\midrule
		&  & \multicolumn{3}{c}{$T_{Chen}$}& \multicolumn{3}{c}{$T_{Wu}$} \\
		\cmidrule(lr){3-5} \cmidrule(lr){6-8} 
		& $K $ & $K_{0}=K-2$ & $K_{0}=K-1$ & $K_{0}=K$
		& $K_{0}=K-2$ & $K_{0}=K-1$ & $K_{0}=K$
		\\
		
		\midrule
		
		& $K = 3$ & \textbf{1.00} & \textbf{1.00} & 0.04& \textbf{1.00} & 0.84 & 0.06\\
		& $K = 4$ & \textbf{1.00} & \textbf{1.00} & 0.05 & 0.99 & 0.47 & 0.05 \\
		& $K = 5$ & \textbf{1.00} & 0.85 & 0.06 & 0.91 & 0.33 & 0.06 \\
		& $K = 6$ & 0.96 & 0.39 & 0.06 & 0.77 & 0.25 & 0.05 \\
		& $K = 7$ & 0.74 & 0.24 & 0.04 & 0.62 & 0.22 & 0.06 \\
		\bottomrule
	\end{tabular}
\end{table}
Finally, It should be noted that while longer cycles (e.g., 7-cycles and 8-cycles) could theoretically improve statistical power, their benefits are often compromised by the substantial variance they introduce. Furthermore, the accompanying increase in computational complexity leads to higher computational costs. Based on these two considerations, our analysis focuses specifically on 3-cycles, 5-cycles, and 6-cycles motifs.

\section{Main Result} \label{sec:3}
\subsection{Test statistics}\label{sec:3-1}
Based on the motivation in Chapter \ref{sec:2}, we selected the statistic $T$ that includes three types of cyclic structures, defined as follows:
\begin{equation}
	T = \frac{1}{\sqrt{28}} \left[ \operatorname{tr}(\tilde{A}^6+\tilde{A}^5-6\tilde{A}^4-4\tilde{A}^3+9\tilde{A}^2+2\tilde{A}) - 2n - 1 \right].
	\label{7}
\end{equation}\par
Integrating the works of Wang and Yao (\citeyearNP{Wang2021b}) with Bai (\citeyearNP{Bai2010}), we establish Theorem \ref{thm:1} below.
\begin{theorem}\label{thm:1}
	Let $\tilde{A}$ be given as in (\ref{3}). Then,
	\[
	T = \frac{1}{\sqrt{28}} \left[\operatorname{tr}(\tilde{A}^6+\tilde{A}^5-6\tilde{A}^4-4\tilde{A}^3+9\tilde{A}^2+2\tilde{A}) - 2n - 1 \right] \xrightarrow{d} N(0,1),
	\]
	where $\xrightarrow{d}$ means convergence in distribution.
\end{theorem}
\par
Based on Theorem \ref{thm:1}, we can employ the newly constructed test statistic $T$ to test the true number of communities in a community network. This approach, however, encounters an inevitable challenge: the population parameter $B$ is often unknown. Consequently, we need to obtain an effective estimate of $B$ to compute the simplified normalized adjacency matrix $\tilde{A}$ and the test statistic $T$. In the following Theorem \ref{thm:2}, we demonstrate that when Assumptions~\ref{assumption1} and~\ref{assumption2} hold, and when the community label is a strongly consistent estimated label vector obtained via classification methods such as spectral clustering, the test statistic $T$ computed using the maximum likelihood estimator $\hat{B}$ of $B$ still asymptotically follows a standard normal distribution. As described in Lei (\citeyearNP{Lei2016}), the maximum likelihood estimator of B can be obtained as follows:
\begin{equation}
	\widehat{B}_{kl} = 
	\left\{
	\begin{array}{ll}
		\dfrac{\sum\limits_{i\in\mathcal{N}_{k},\ j\in\mathcal{N}_{l}} A_{ij}}{n_{k}n_{l}}, & k\neq l, \\[4ex] 
		\dfrac{\sum\limits_{i,j\in\mathcal{N}_{k},\ i\neq j} A_{ij}}{n_{k}(n_{l}-1)}, & k=l,
	\end{array}
	\right.\label{8}
\end{equation}
where $\mathcal{N}_{k} = \left\{ i: 1 \leq i \leq n,\ g_{i} = k \right\}$
and $n_{k} = \left\lvert \mathcal{N}_{k} \right\rvert$ for all $1 \leq k \leq K_{0}$. 
Then, let $\widehat{P}_{ij} = \widehat{B}_{\widehat{g}_{i}\widehat{g}_{j}}$, we obtain the empirical normalized adjacency matrix $\widehat{A}$ as follows:
\begin{equation}
	\widehat{A} = 
	\left\{
	\begin{array}{ll}
		\dfrac{A_{ij} - \widehat{P}_{ij}}{\sqrt{n\widehat{P}_{ij}\left(1 - \widehat{P}_{ij}\right)}}, & i \neq j, \\[8pt]
		0, & i = j.
	\end{array}
	\right. \label{9}
\end{equation}
$\widehat{g}$ is the strongly consistent estimator of community label $g$.
\begin{assumption}\label{assumption1}
	The entries of $B$ are uniformly bounded away from $0$ and $1$, and all rows of $B$ are distinct.
\end{assumption}
\begin{assumption}\label{assumption2}
There exists a constant $c>0$, such that $\min\limits_{1 \leq k \leq K} n_k \geq \frac{cn}{K}$ holds for all $n$. 
\end{assumption}
\begin{theorem}\label{thm:2}
	Suppose that Assumptions 1 and 2 are satisfied. Let $\widehat{A}$ be defined as in (\ref{9}) using estimators $\widehat{P}_{ij}$'s.  Then, under the null hypothesis, if $K=O(\sqrt{n}/\log n)$, as $n\rightarrow\infty$, 
	\[
	\widehat{T}=\frac{1}{\sqrt{28}}\left[\operatorname{tr}(\widehat{A}^6+\widehat{A}^5-6\widehat{A}^4-4\widehat{A}^3+9\widehat{A}^2+2\widehat{A})-2n-1\right]\xrightarrow{d}N(0,1).
	\]
\end{theorem}
Theorem \ref{thm:2} demonstrates that when maximum likelihood estimator $\widehat{B}$ is used to estimate $B$, $\widehat{T}$ still converges in distribution to the standard normal distribution. Under DCSBM, Theorem \ref{thm:3} demonstrates that when maximum likelihood estimator $\widehat{B}$ is used to estimate $B$, $T_{dc}$ likewise converges in distribution to the standard normal distribution. The definition of the normalized adjacency matrix 
$\widehat{A}^{\prime}$ is as follows:
\begin{equation}
	\widehat{A}^{\prime}_{ij} =
	\begin{cases}
		\dfrac{A_{ij} - \overline{P}_{ij}}{\sqrt{n \overline{P}_{ij} (1 - \overline{P}_{ij})}}, & i \neq j, \\
		0, & i = j,
	\end{cases}\label{10}
\end{equation}
where $\overline{P}_{ij} = \theta_{i}\theta_{j}\widehat{B}_{\widehat{g}_{i}\widehat{g}_{j}}$, and $\theta_{i}$ is the degree parameter of node $i$. The direct application of this model introduces a parameter non-identifiability issue. This problem arises because different combinations of parameters can yield identical probability distributions for the observed network. For example, simultaneously scaling all individual degree parameters ($\theta_i$) and the block probability matrix ($\widehat{B}$) by reciprocal factors leaves the edge probability $\bar{P}_{ij}$ unchanged. To resolve this ambiguity and ensure the uniqueness of parameter estimates, an identifiability constraint is imposed as follow: $\sum_{i} \theta_{i} \mathbf{I}(\widehat{g}_{i} = k) = n_{k}$. This constraint stipulates that for every community $k$, the sum of the degree parameters $\theta_i$ for all nodes assigned to $k$ must equal the community's size, $n_k$. Effectively, this standardizes the degree parameters by fixing the total "degree weight" within each community.

\begin{theorem}\label{thm:3}
	Suppose that Assumptions 1 and 2 are satisfied. Let $\widehat{A}^{\prime}$ be defined as in (\ref{10}) using estimators $\bar{P}_{ij}$'s. Then, under the null hypothesis, if $K=O(\sqrt{n}/\log n)$, as $n\rightarrow\infty$, 
	\[
	T_{dc}=\frac{1}{\sqrt{28}}\left[\operatorname{tr}(\widehat{A}^{\prime 6}+\widehat{A}^{\prime5}-6\widehat{A}^{\prime 4}-4\widehat{A}^{\prime 3}+9\widehat{A}^{\prime 2}+2\widehat{A}^{\prime})-2n-1\right]\xrightarrow{d} N(0,1).
	\]
\end{theorem}

\subsection{Hypothesis testing algorithm}\label{sec:3-2}
In this section, we adopted the same sequential hypothesis testing algorithm as Wu and Hu (\citeyearNP{WuQ2024}). Similarly, we employ the classical spectral approach von Luxburg (\citeyearNP{Von2007}) in the step 4. It should be noted that other state-of-the-art classification methods could also be utilized for community detection here. In the real data analysis in Section \ref{sec:5}, Algorithm \ref{alg1} will be adopted to predict the true number of communities $\widehat{K}$.
\begin{algorithm}
		\caption{Hypothesis Testing Algorithm under SBM}\label{alg1}
		\begin{algorithmic}[1]
			\Function{HypothesisTest}{$A$}
			\State Initialize $K_{0} = 1$
			\While{$\widehat{T}(K_{0}) \geq t_{1-\alpha/2}$}
			\State \textsc{CommunityDetect}($A$, $K_{0}$)
			\State Compute $\widehat{T}(K_{0}) = \frac{1}{\sqrt{28}}\left[\operatorname{tr}(\widehat{A}^6+\widehat{A}^5-6\widehat{A}^4-4\widehat{A}^3+9\widehat{A}^2+2\widehat{A})-2n-1\right]$
			\State $K_{0} = K_{0} + 1$
			\EndWhile
			\State $\widehat{K} = K_{0}$
			\State \Return $\widehat{K}$
			\EndFunction
		\end{algorithmic}	
		$t_{1-\alpha/2}$ denotes the upper $\alpha$/2 quantile of the standard normal distribution, i.e., $z_{1-\alpha/2}$.
\end{algorithm}

\section{Numerical Simulation}\label{sec:4}
The hypothesis test is $H_0 \colon K=K_{0}$ v.s. $H_1 \colon K>K_{0}$. To demonstrate the favorable robustness and statistical power of the statistic proposed in this paper, we established a series of numerical simulations.

\subsection{The null distribution}\label{sec:4-1}
\begin{figure}[htbp]
\centering
\includegraphics[width=\linewidth]{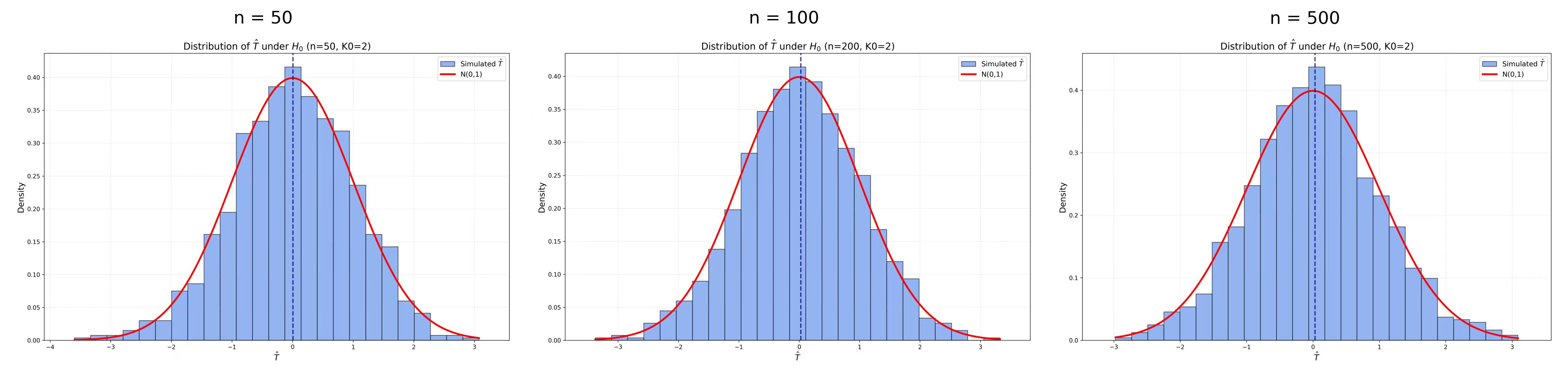}
\caption{Histograms of $\widehat{T}$ under sample sizes (node counts) of 50, 100, and 500. Red curve present the pdf of $N(0,1)$.}
\label{fig:target-2}
\end{figure}

We conduct numerical experiments in this section to demonstrate the performance of the statistic $\widehat{T}$ under the null hypothesis. The experimental setup follows the same configuration as in \citeA{WuQ2024}: two equal-sized communities are defined with $B_{11}=B_{22}=0.7$ and $B_{12}=B_{21}=0.3$. Community network sizes are considered with node counts set to $n=50$, $n=100$, and $n=500$, respectively. The number of independent realizations is set to 1,000. Each node is assigned to any community with a probability of $\frac{1}{K}$. Figure~\ref{fig:target-2} presents the simulated histogram of the test statistic $\widehat{T}$ under $H_0$. A visual comparison with the red curve, which represents the probability density function of the standard normal distribution $N(0,1)$, indicates that the null distribution of the statistic closely approximates its limiting distribution.

\subsection{The size and power of $\widehat{T}$ under different community separability conditions in the SBM}\label{sec:4-2}
In common simulation studies, the probability matrix $B$ is often constructed using formulas such as $B = p_{base} * [a + b\times \mathbf{1}(k = l)]$, where $p_{base}$ means probability base. Such configurations, however, are limited to specific scenarios and fail to comprehensively capture the performance of the test statistic under diverse and complex conditions. Moreover, they cannot adequately reflect the varying proportions of cyclic motifs within communities. To address this, while keeping the global connection density fixed, we introduce a community separability parameter to represent different configurations of internal-community cyclic motifs. Community separability, denoted as $r$, is defined as $r=B_{kk}/B_{kl}$. Then, the new network connection probabilities $\tilde{B}_{kk}$ and $\tilde{B}_{kl}$ were then determined according to the prescribed community separability $r$, as detailed below,
\begin{equation}
	\begin{aligned}
		&d=(B_{kk}+B_{kl}*(K-1))/K,\\
		\tilde{B}_{kl}&=d*K/(r+K-1), \tilde{B}_{kk}=r*\tilde{B}_{kl}.
	\end{aligned}\label{eq:community-separability}
\end{equation}\par
When community separability is low, the difference between $\tilde{B}_{kk}$ and  $\tilde{B}_{kl}$ diminishes. In this regime, the relative abundance of 3-cycles within communities increases compared to that of 5-cycles and 6-cycles. This variation arises from the homogenization of connection probabilities, which facilitates the formation of simpler motifs while constraining the development of more complex ones. At a medium level of separability, the proportion of 5-cycles becomes more prominent. Under high separability, the relative contribution of 6-cycles rises. Actually, a higher degree of community separability favors the emergence of complex cyclic motifs, such as hexagons, within communities, whereas a reduction in separability leads to simpler motifs, like triangles, being more readily formed. Additionally, it is important to note that increasing the probability base elevates the absolute counts of all l-cycles within communities.\par

\begin{figure}[htbp]
\centering
\includegraphics[width=\linewidth]{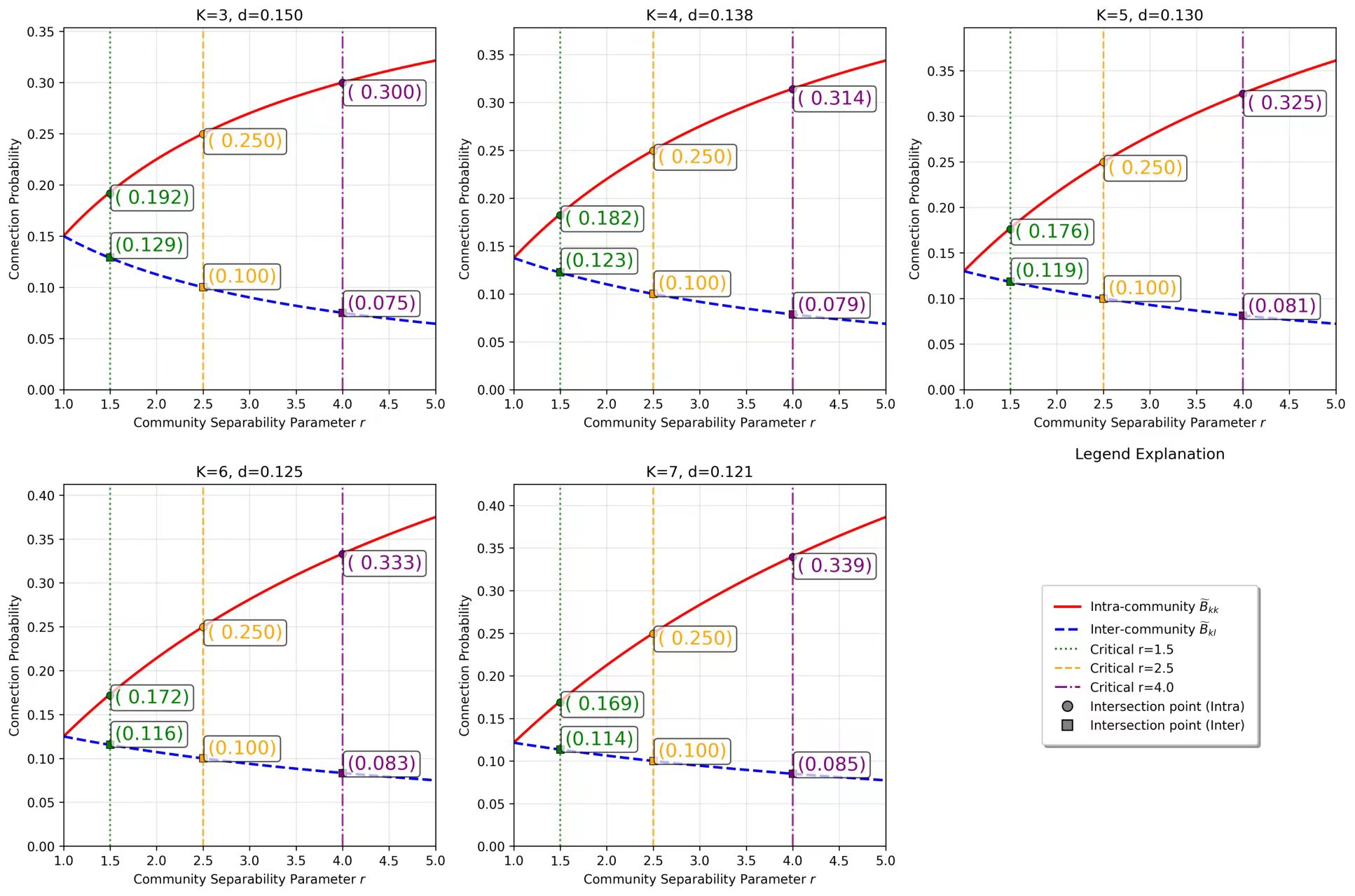}
\caption{Connection Probabilities $(\tilde{B}_{kk},\tilde{B}_{kl})$ versus Community Separability $r$ for $K\in\{3,4,5,6,7\}$.}
\label{fig:target-3}
\end{figure}

Based on this framework, we construct three distinct simulation scenarios characterized by low ($r=1.5$), medium ($r=2.5$), and high ($r=4$) community separability. Furthermore, to thoroughly demonstrate the robustness of our proposed test statistic, we employ ten different $p_{base}$, ranging from 0.01 to 0.1. The parameters $a$ and $b$ are set to 2 and 3, respectively. As an illustration, we first set the parameters as follows: $p_{base}=0.05$, with a community separability parameter $r=2.5$. When the number of communities $K=3$, the global network density is calculated to be $d=0.15$. By systematically varying the separability parameter $r$, the corresponding intra-community connection probability $\tilde{B}_{kk}$ and inter-community connection probability $\tilde{B}_{kl}$ can be obtained. The resulting relationships between these connection probabilities ($\tilde{B}_{kk}$, $\tilde{B}_{kl}$) and the community separability parameter $r$ for different numbers of communities $K$ are presented in Figure~\ref{fig:target-3}. As shown in Figure~\ref{fig:target-3}, for $K=3$ and a medium level of community separability ($r=2.5$), the intra-community connection probability $\tilde{B}_{kk}$ is 0.25, while the inter-community connection probability $\tilde{B}_{kl}$ is 0.1. When a high community separability ($r = 4$) is imposed, the probabilities are adjusted to $\tilde{B}_{kk} = 0.3$ and $\tilde{B}_{kl} = 0.075$, thereby amplifying the difference between communities. In contrast, a low separability ($r = 1.5$) results in adjusted probabilities of $\tilde{B}_{kk} = 0.192$ and $\tilde{B}_{kl} = 0.129$, which narrows the inter-community difference. Notably, all three probability configurations share an identical global density. This design, incorporating three levels of separability, allows for a more thorough assessment of the statistic's robustness.\par

\begin{figure}[htbp]
\centering
\includegraphics[width=\linewidth]{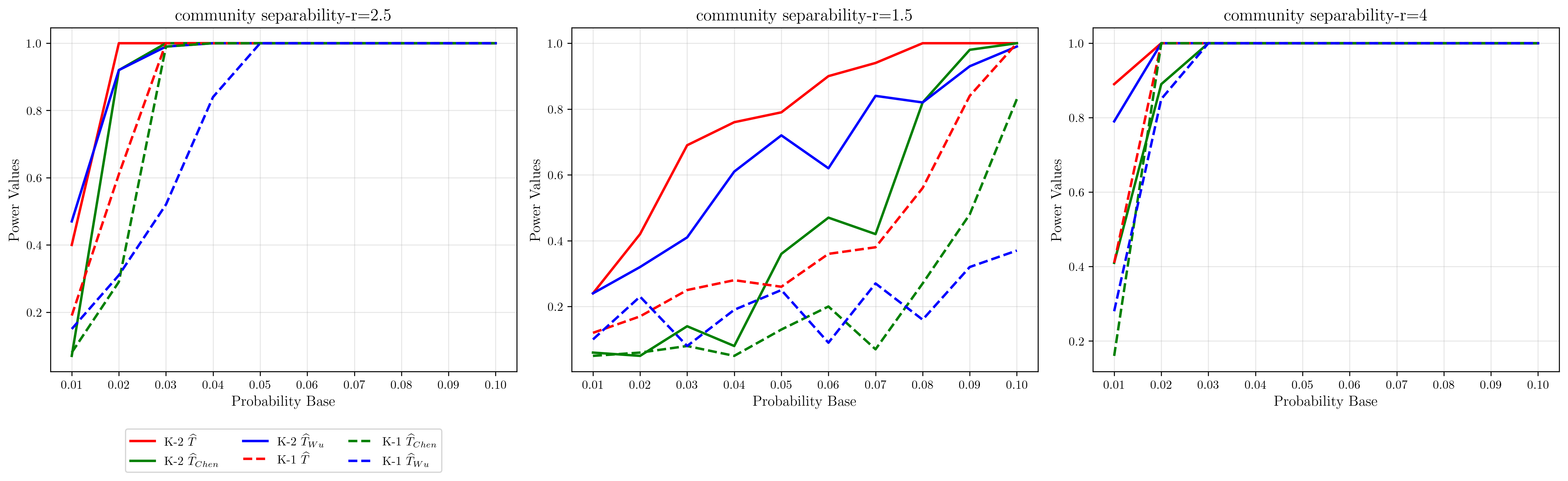}
\caption{Statistical power of community detection tests for $K=3$ under varying separability conditions with $K_0=K-1$ and $K-2$ (SBM).}
\label{fig:target-4}
\end{figure}

\begin{figure}[htbp]
\centering
\includegraphics[width=\linewidth]{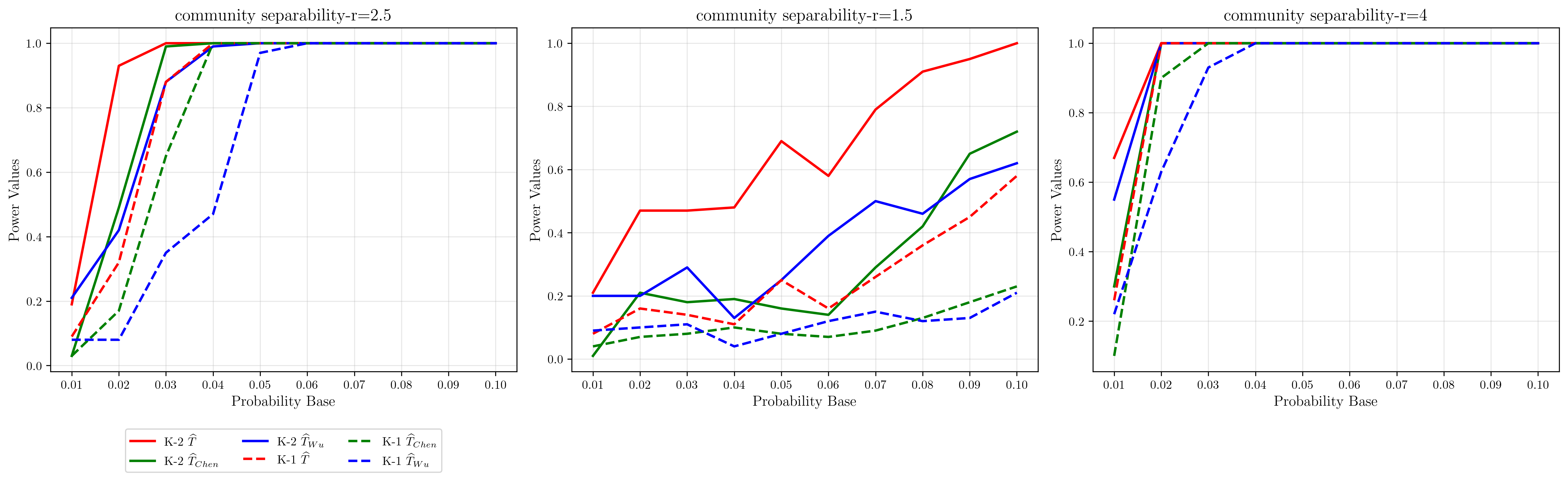}
\caption{Statistical power of community detection tests for $K=4$ under varying separability conditions with $K_0=K-1$ and $K-2$ (SBM).}
\label{fig:target-5}
\end{figure}

\begin{figure}[htbp]
\centering
\includegraphics[width=\linewidth]{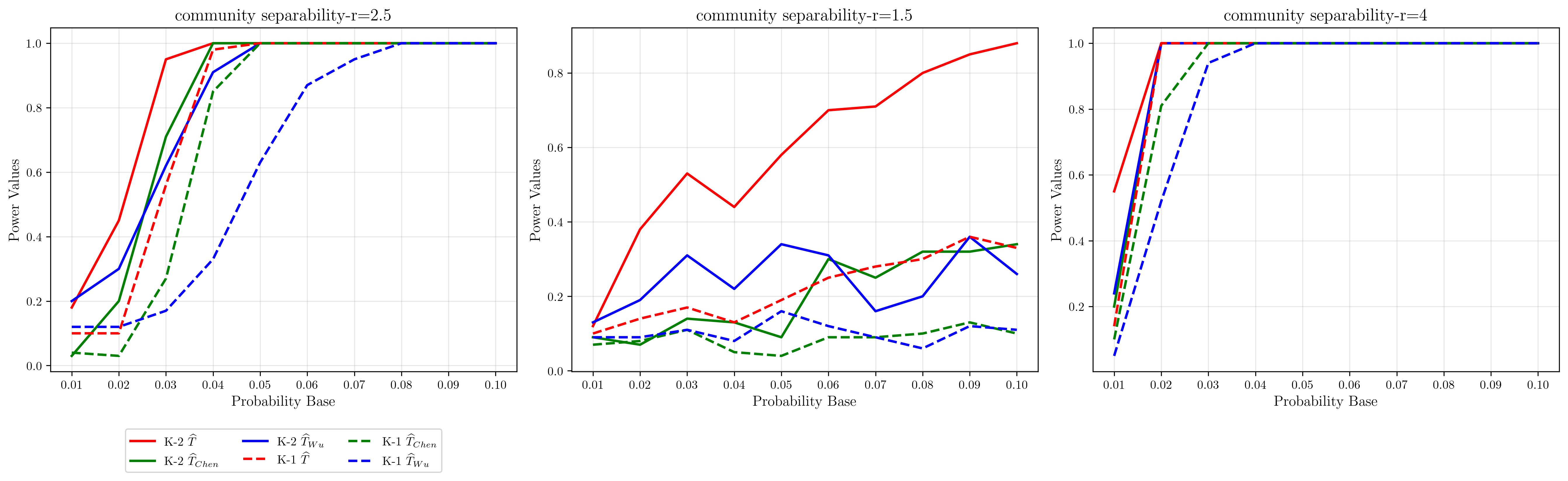}
\caption{Statistical power of community detection tests for $K=5$ under varying separability conditions with $K_0=K-1$ and $K-2$ (SBM).}
\label{fig:target-6}
\end{figure}

\begin{figure}[htbp]
\centering
\includegraphics[width=\linewidth]{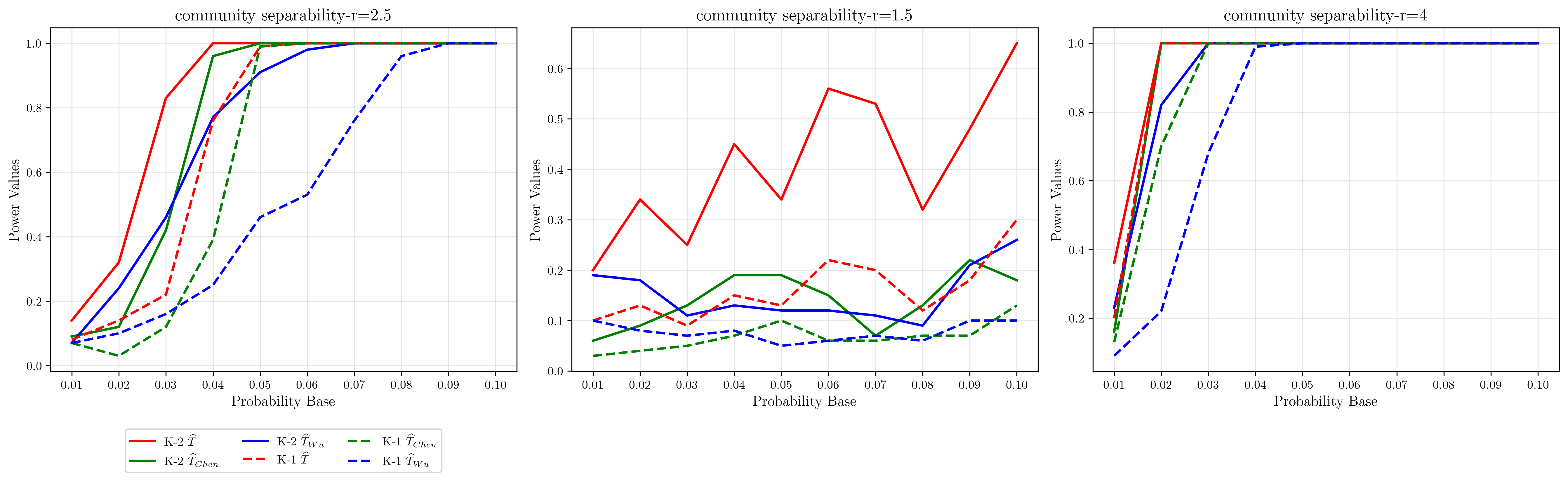}
\caption{Statistical power of community detection tests for $K=6$ under varying separability conditions with $K_0=K-1$ and $K-2$ (SBM).}
\label{fig:target-7}
\end{figure}

\begin{figure}[htbp]
\centering
\includegraphics[width=\linewidth]{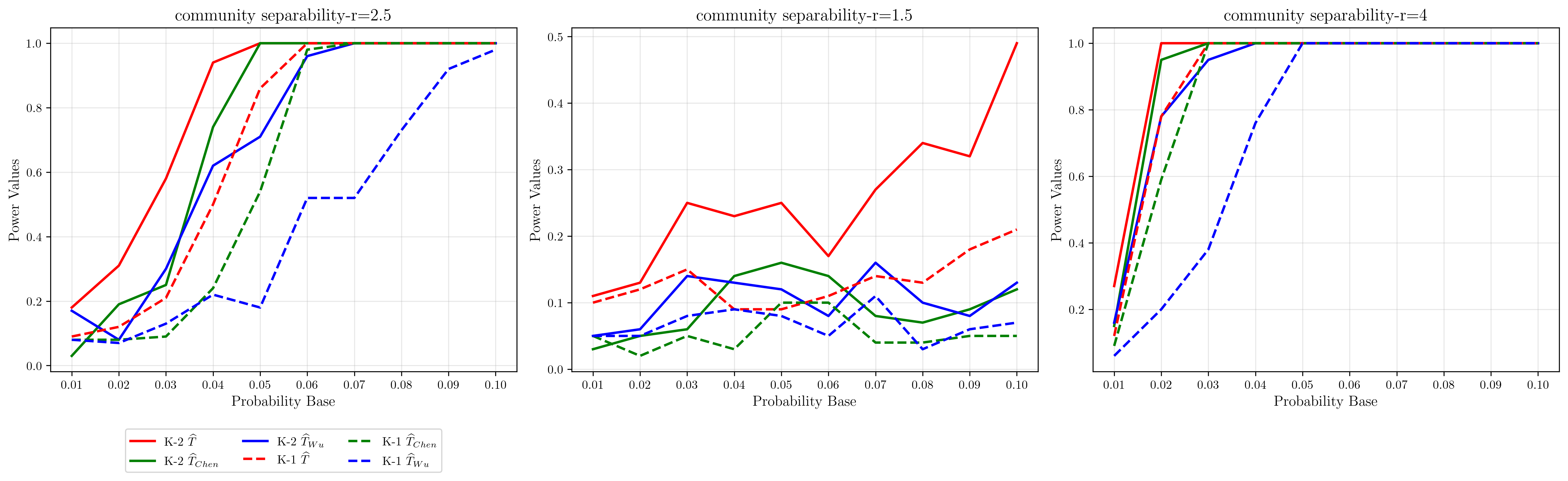}
\caption{Statistical power of community detection tests for $K=7$ under varying separability conditions with $K_0=K-1$ and $K-2$ (SBM).}
\label{fig:target-8}
\end{figure}

Finally, the probability matrix $B$ is formally defined as: $B=p_{base}*[2+3*\mathbf{1}(k=l)], p_{base}=0.01,...,0.1$. Other experimental settings are as follows: the true number of communities $K \in \{3,4,5,6,7\}$ and the community network size $n = 100K$. Each node is assigned to any community with a probability of $\frac{1}{K}$. The results obtained from 1000 independent simulation replications. The empirical sizes of all test statistics are close to 0.05 when $K = K_{0}$. Size results are omitted for brevity. Figures~\ref{fig:target-4}--\ref{fig:target-8} show the power of the statistics across the three community separability conditions.\par

As illustrated in Figures~\ref{fig:target-4}--\ref{fig:target-8}, under high community separability ($r=4$), the intra-community connection probability substantially exceeds the inter-community probability. This structural disparity promotes the formation of abundant $l$-cycle motifs within communities. While both $T_{Wu}$ (relying on 3-cycles) and $T_{Chen}$ (relying on 6-cycles) exhibit reasonably good performance under such conditions, the proposed statistic $\widehat{T}$ consistently achieves full power earlier. This superior performance stems from its ability to simultaneously leverage information from multiple cyclic motifs---specifically triangles, pentagons, and hexagons---enabling more robust signal detection across diverse network configurations.

When the community separability is moderate ($r=2.5$), the internal-community probability remains somewhat higher than the inter-community probability. This imbalance alters the internal structure of communities, leading to a shift in the relative prevalence of different $l$-cycles: the proportion of 6-cycles decreases while that of 3-cycles increases. Since the proposed statistic $\widehat{T}$ can simultaneously capture multiple types of cyclic motifs, it retains higher detection power than $T_{Wu}$ and $T_{Chen}$, which rely solely on a single motif type. This demonstrates the adaptive advantage of the multi-motif fusion strategy.

Under low community separability ($r=1.5$), the difference between the internal- and inter-community connection probabilities diminishes. Concurrently, the disparity in single cyclic motif counts inside versus outside communities diminishes. Since $\widehat{T}_{Wu}$ and $\widehat{T}_{Chen}$ are sensitive only to a single specific cyclic motif, their power shows a significant decline. In contrast, because $\widehat{T}$ is sensitive to three types of cyclic motifs, it can extract information from a richer set of structural signals, thereby achieving better power and ensuring robust performance even in low-separability settings.

\subsection{The size and power of $T_{dc}$ under different community separability conditions in the DCSBM}\label{sec:4-3}
\citeA{ChenD2025} followed \citeA{Zhao2012} to construct the degree parameter $\theta$ of DCSBM. For ease of comparison, this section also adopts the same configuration. The $\theta_{i}$ is set as follows:
\[
\theta_{i} = 
\begin{cases}
	u_{i}, & \text{with probability } 0.8, \\
	9/11, & \text{with probability } 0.1, \\
	13/11, & \text{with probability } 0.1,
\end{cases}
\]
where $ u_{i} $ is from Uniform $[4/5, 6/5]$. In practice, the degree parameter $\theta$ is unknown. Here, we use maximum likelihood to estimate the degree of each node:
\[\widehat{\theta}_i = \frac{n_{k}d_i}{\sum_{j: g_j = g_i} d_j},\]
where $d_i = \sum_{1 < j < n} A_{ij}$. Note that the estimators $\widehat{\theta}_i$, $\bar{P}_{ij}$, and $\bar{A}_{ij}$ are derived using the same procedure for both $\bar{T}_{Chen}$ and $\bar{T}_{Wu}$. As in the previous section, we still consider different community separability.

For the degree parameter setting in this section with $E(\theta)=1$, the computational frameworks for determining connectivity probabilities $\tilde{B}_{kk}$ and $\tilde{B}_{kl}$ under fixed global density $d$ are mathematically equivalent to those described by equation (\ref{eq:community-separability}) in the SBM. Aside from the configuration of the degree parameters, this section maintains an almost identical setup to the previous subsection. 

First, we defined ten distinct parameter sets, where a base probability value was given by $p_{base}*[2 + 3 \times \mathbf{1}(k=l)]$ with $p_{base}$ ranging from 0.01 to 0.1. For each set, and under the constraint of a fixed global density $d$, the new connection probabilities $\tilde{B}_{kk}$ and $\tilde{B}_{kl}$ were then determined according to equation (\ref{eq:community-separability}).

\begin{figure}[htbp]
\centering
\includegraphics[width=\linewidth]{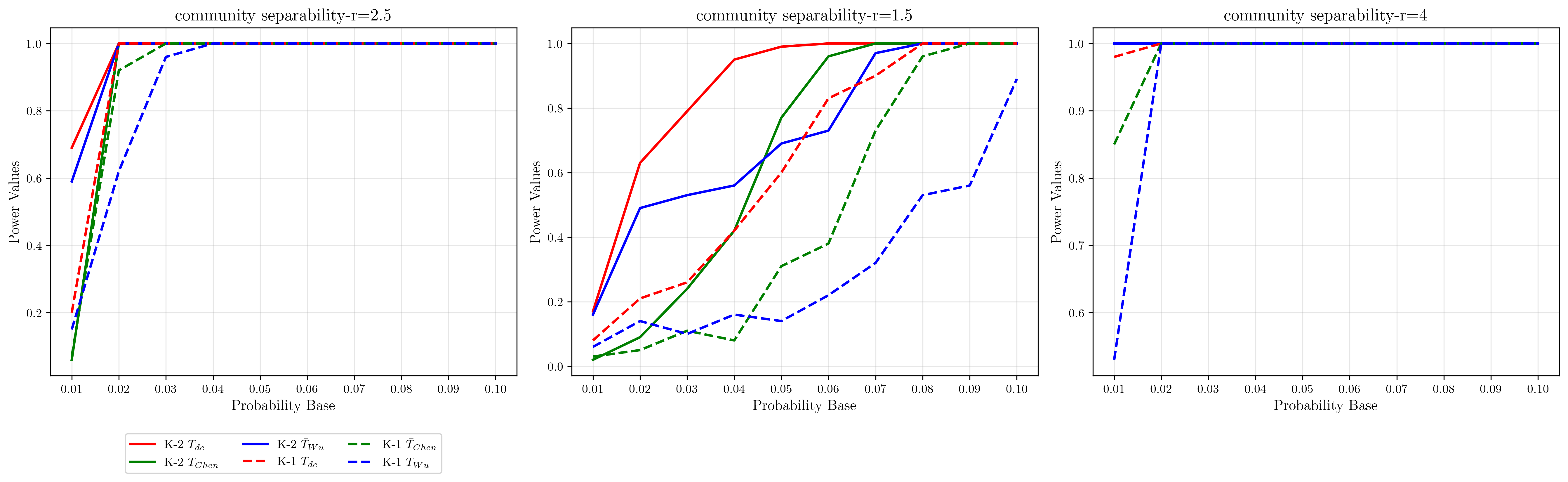}
\caption{Statistical power of community detection tests for $K=3$ under varying separability conditions with $K_0=K-1$ and $K-2$ (DCSBM).}
\label{fig:target-9}
\end{figure}

\begin{figure}[htbp]
\centering
\includegraphics[width=\linewidth]{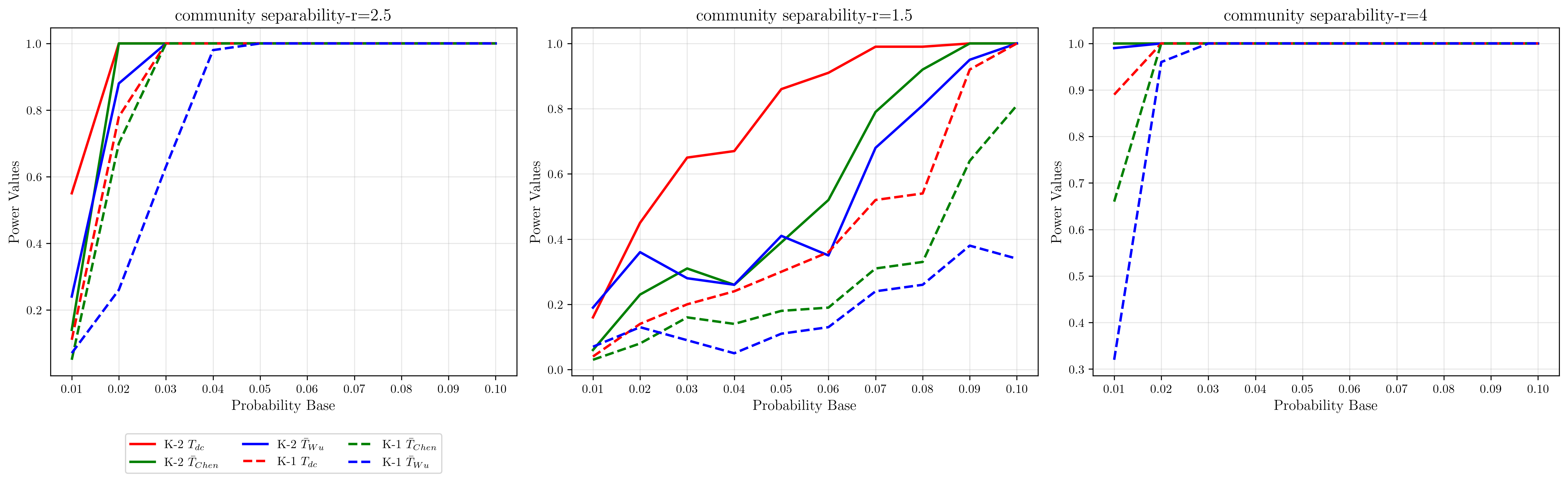}
\caption{Statistical power of community detection tests for $K=4$ under varying separability conditions with $K_0=K-1$ and $K-2$ (DCSBM).}
\label{fig:target-10}
\end{figure}

\begin{figure}[htbp]
\centering
\includegraphics[width=\linewidth]{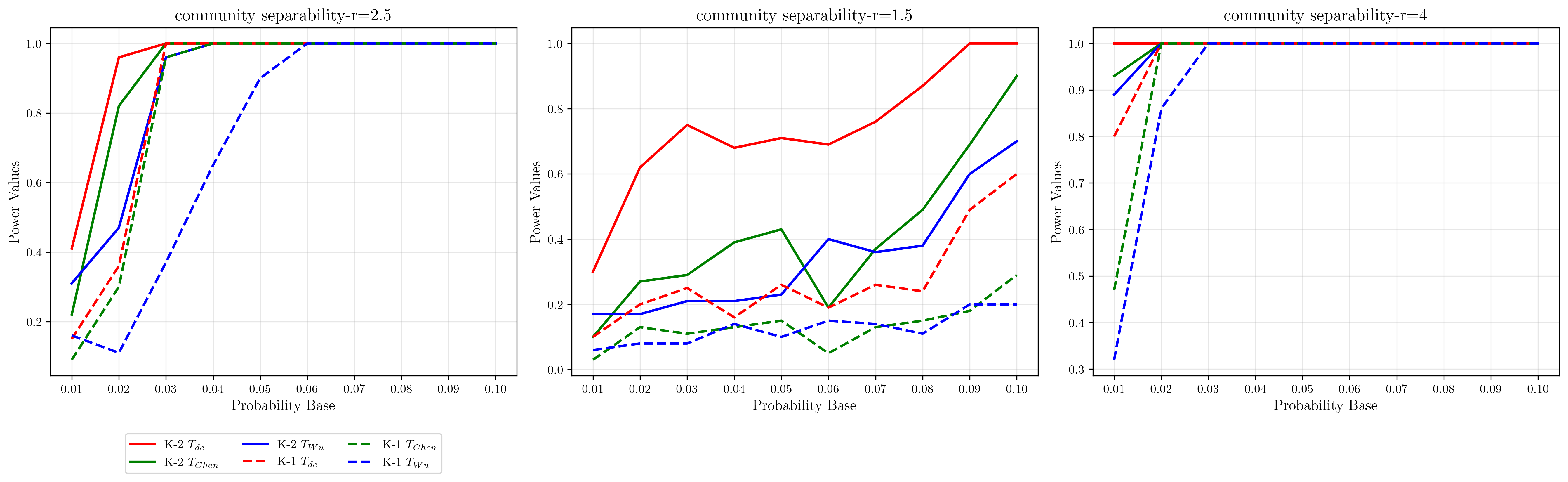}
\caption{Statistical power of community detection tests for $K=5$ under varying separability conditions with $K_0=K-1$ and $K-2$ (DCSBM).}
\label{fig:target-11}
\end{figure}

\begin{figure}[htbp]
\centering
\includegraphics[width=\linewidth]{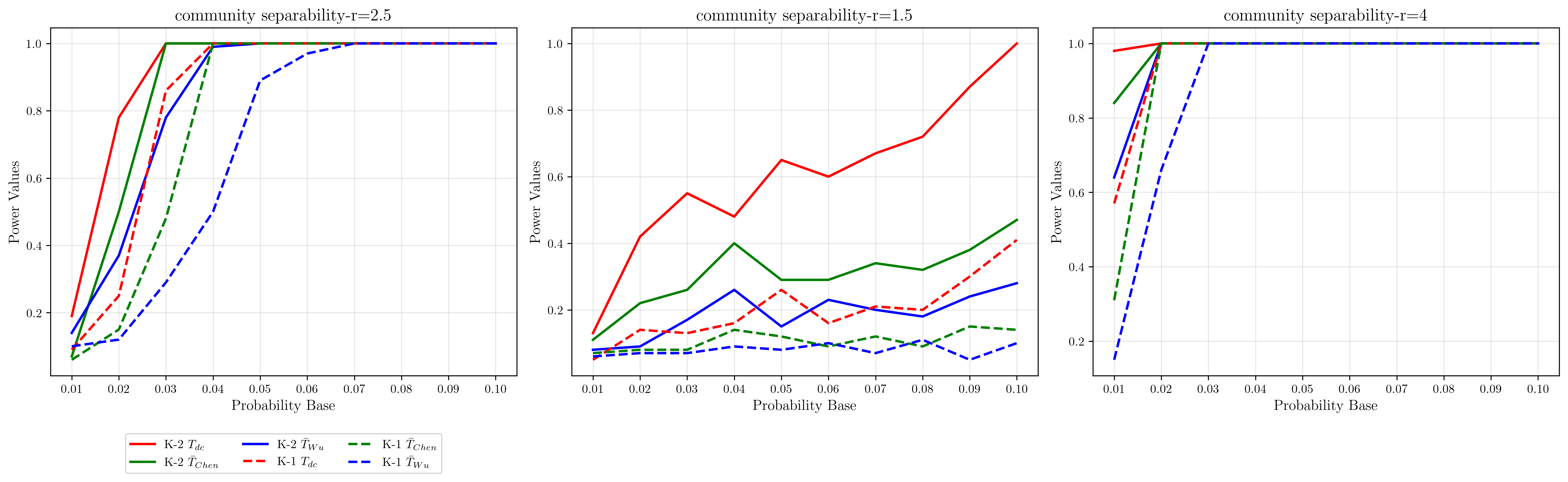}
\caption{Statistical power of community detection tests for $K=6$ under varying separability conditions with $K_0=K-1$ and $K-2$ (DCSBM).}
\label{fig:target-12}
\end{figure}

\begin{figure}[htbp]
\centering
\includegraphics[width=\linewidth]{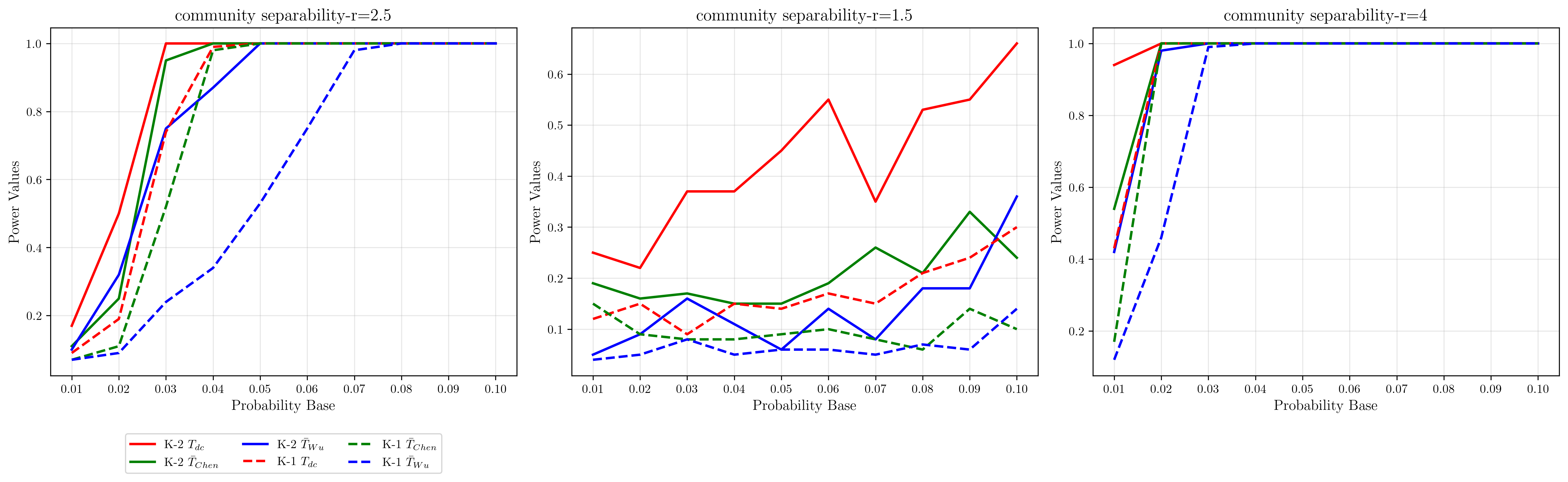}
\caption{Statistical power of community detection tests for $K=7$ under varying separability conditions with $K_0=K-1$ and $K-2$ (DCSBM).}
\label{fig:target-13}
\end{figure}

Second, the true number of communities $K\in\{3,4,5,6,7\}$. Under the SBM, we constructed diverse scenarios by varying the community separability to investigate the impact of cyclic motifs abundance on statistical power. For the DCSBM, we increased the network size to $n = 150K$ nodes to indirectly enhance the richness of cyclic motifs, thereby evaluating the power performance of the test statistics in more complex network environments. Each node is assigned to any community with a probability of $\frac{1}{K}$. The results obtained from 1000 independent simulation replications. The empirical sizes of all test statistics are close to 0.05 when $K = K_{0}$. Size results are omitted for brevity. Figure~\ref{fig:target-9}--\ref{fig:target-13} show the power of the statistics across the three community separability conditions. \par
As can be observed from the figure~\ref{fig:target-9}--\ref{fig:target-13}, under multiple community separability levels and probability bases, the proposed statistic $T_{dc}$ demonstrates superior performance compared to the other two methods. Owing to its heightened sensitivity to the three cyclic motifs (3-cycles, 5-cycles, and 6-cycles), it achieves nearly optimal statistical power among the three compared methods across a wide range of experimental settings. 

\subsection{Summary of Simulation Results}\label{sec:4-4}
In summary, within the framework of the SBM and DCSBM, the experimental configurations encompass a diverse range of community network structural parameters. These include varying connection probabilities, different numbers of nodes, multiple levels of community separability, and distinct null hypothesis testing scenarios (namely, setting $K_0=K-1$ and $K_0=K-2$, where K denotes the true number of communities). The simulation results presented in Sections \ref{sec:4} consistently demonstrate that the proposed statistic, $\widetilde{T}$ (under SBM) and its counterpart $T_{dc}$ (under DCSBM), achieve superior or near-optimal test power across all levels of community separability. This robustly validates our initial hypothesis: by integrating sensitivity to 3-cycles, 5-cycles, and 6-cycles, the new statistic effectively adapts to the shifting dominance of cyclic motifs under different network structures. In scenarios of high community separability, where intra-community connections are dense, the contribution from 6-cycles becomes significant. Conversely, in networks with low separability and sparser connections, the information from the more abundant 3-cycles plays a primary role. Meanwhile, in networks with medium separability, the contribution from 5-cycles becomes more significant. In contrast, methods sensitive to only a single motif, such as 3-cycles ($\widehat{T}_{Wu}$) or 4-cycles ($T_{Chen}$), experience a sharp decline in power outside their specific advantageous scenarios. Consequently, $T$ achieves genuine performance and robustness.

Furthermore, the exceptional performance of $T_{dc}$ within the more complex DCSBM, which incorporates node degree heterogeneity, further validates the effectiveness of our approach. This not only reinforces the method's validity but, more importantly, highlights its substantial potential for practical applications, as real-world networks frequently exhibit significant degree heterogeneity. The strategy of multi-motif fusion enhances the capability to capture complex network structures, ensuring that the test's power remains stable even when the model is extended to account for greater realism.

\section{Real Data Application}\label{sec:5}
In 2004, Krebs (\citeyearNP{Newman2006PRE}) compiled a network dataset based on online purchasing behavior of U.S. political books on Amazon. These books covered political perspectives surrounding the 2004 U.S. presidential election, and the analysis of the data was used to gauge public support for liberal and conservative ideologies in the United States. The dataset captures \textquotedblleft co-purchase\textquotedblright{} behavior, where an edge is established between two books if they were frequently bought together by the same customer. This network containing 105 nodes (books) and 441 edges. \citeA{Newman2006PRE} identified four distinct communities within the network: two large clusters---one almost entirely composed of liberal books and the other predominantly consisting of conservative books---along with two smaller communities containing the remaining centrist books.

\begin{figure}[htbp]
\centering
\includegraphics[width=\linewidth]{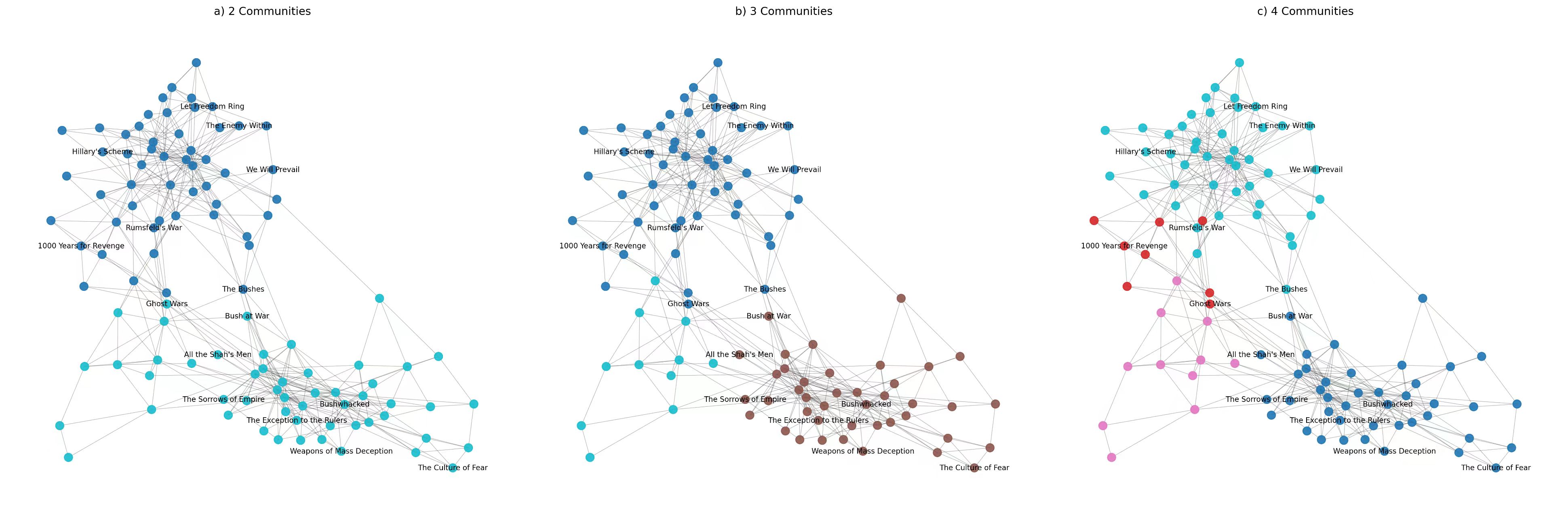}
\caption{Community detection results for the \textquotedblleft political book\textquotedblright{} dataset under three different specified community numbers.}
\label{fig:target-14}
\end{figure}

Here, we used Algorithm~\ref{alg1} to estimate the true number ($K$) of the above communities network. Table~\ref{tab:target-pvalues} lists the p-values corresponding to each tested $K_0$ during the sequential testing procedure of Algorithm~\ref{alg1}. As shown in Table~\ref{tab:target-pvalues}, Algorithm~\ref{alg1} estimates that the network contains four communities, which is consistent with the finding reported by Newman. Figure~\ref{fig:target-14} visualizes the community assignments obtained from spectral clustering during the sequential testing procedure of Algorithm~\ref{alg1}.

The second dataset is a widely used classic collection. From 1995 and 2001, \citeA{Lusseau2003} observed 62 bottlenose dolphins and 159 social associations among them in Doubtful Sound, New Zealand. Each dolphin represents a node, while edges represent preferential associations between each pair of dolphins. \citeA{LiuW2016} suggested that a division into four communities is well justified.

\begin{figure}[htbp]
\centering
\includegraphics[width=\linewidth]{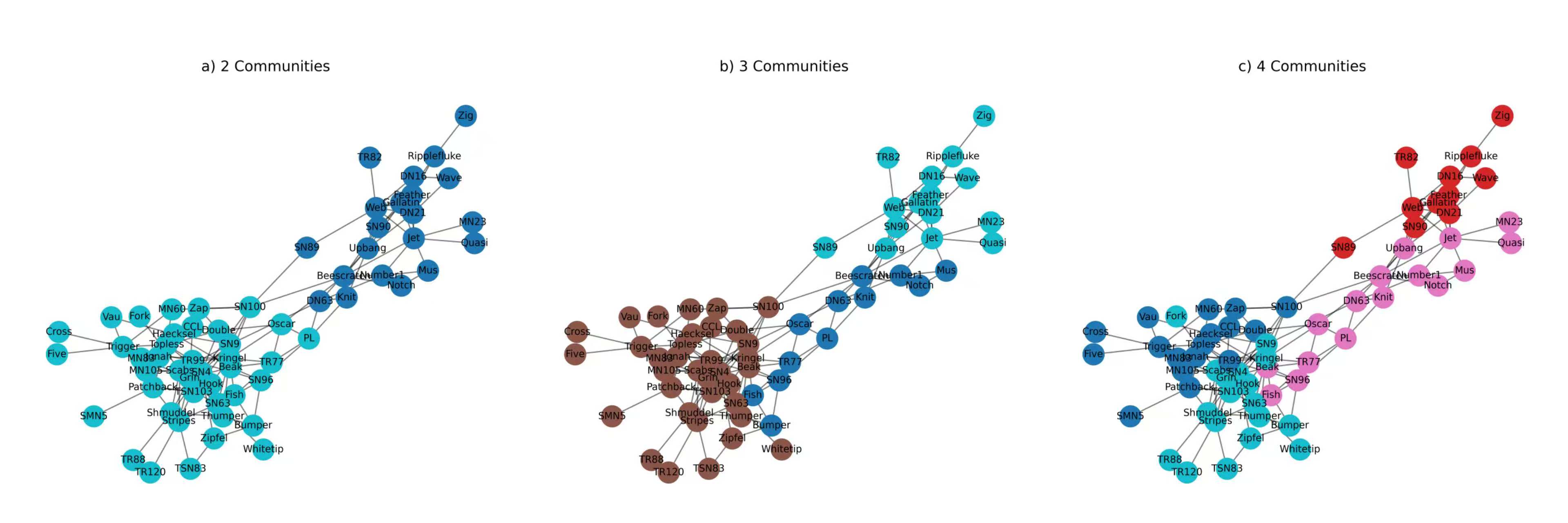}
\caption{Community detection results for the \textquotedblleft dolphins\textquotedblright{} dataset under three different specified community numbers.}
\label{fig:target-15}
\end{figure}

Similarly, we used Algorithm~\ref{alg1} to estimate the true number of communities in the second network. The p-values in Table~\ref{tab:target-pvalues} indicate that Algorithm~\ref{alg1} estimates this network to contain four communities. This finding resonates with the prediction made by Liu. Following the same format as Figure~\ref{fig:target-14}, Figure~\ref{fig:target-15} visualizes the community assignments obtained from spectral clustering for the second network.

\begin{table}[htbp]
\centering
\caption{P-values of the Political Books dataset and the Bottlenose Dolphin dataset across different values of $K_0$.}
\label{tab:target-pvalues}
\begin{tabular}{lcc}
\toprule
Dataset & $K_0$ & $P$-value \\
\midrule
Political Books    & 2 & 0.0269 \\
                   & 3 & 0.0445 \\
                   & 4 & 0.0583 \\
\midrule
Bottlenose Dolphin & 2 & 0.0312 \\
                   & 3 & 0.0484 \\
                   & 4 & 0.0691 \\
\bottomrule
\end{tabular}
\end{table}


\section{Conclusion}\label{sec:6}
This paper approaches from the perspective of cyclic motifs and proposes a novel test statistic for community networks by improving linear spectral statistics. This test statistic achieves higher power compared to those of \citeA{WuQ2024} and \citeA{ChenD2025} under diverse complex scenarios in section~\ref{sec:4}. The reasonableness of the test statistic has also been validated using two classic datasets in section~\ref{sec:5}. By accounting for the 3-cycles (triangles), 5-cycles (Pentagons) and 6-cycles (hexagons), the proposed statistic yields superior performance and robustness. A future challenge lies in extending this approach to other models, such as Mixed-Membership SBM \cite{Airoldi2008} and Degree-Corrected Mixed-Membership SBM \cite{JinJ2024,Tracyke2025}, to achieve similarly enhanced results.

Following the approach in \citeA{WuQ2024} and \citeA{ChenD2025}, we now present a detailed proof of Theorem~\ref{thm:1}--\ref{thm:3} in Appendix~\ref{AppendixA}--\ref{AppendixC}.

\begin{appendix}
\section{Proof of Theorem 1}\label{AppendixA}\label{sec:Appendix A}
\begin{lemma}\label{lemma1}
 (Theorem 2.9 in Bai (\citeyearNP{Bai2010})). Let $W_{n} = \dfrac{1}{\sqrt{n}}X_{n}$ be a symmetric matrix. Meanwhile, we call it a \textit{Wigner matrix} if the entries above or on the diagonal of $X_{n}$ are independent but may depend on $n$ and may not necessarily be identically distributed. At this
	point, for $1 \leq i,j \leq n$, if we have $ \mathbb{E}(X_{i,j}) = 0$ and $\mathrm{Var}(X_{i,j}) = 1$, and satisfy the condition that given any positive constant $\eta>0$,
	\begin{equation}\tag{A1}\label{A1}
		\lim_{n \to \infty} \frac{1}{n^{2}} \sum_{i,j} \mathbb{E}\left( |X_{i,j}|^{2} \right)
		\mathbf{I}_{\left\{ |X_{i,j}| \geq \eta \sqrt{n} \right\}} = 0,
	\end{equation}

	then $F_{n}(u)$ converges to $F(u)$ almost surely.  $F(u)$ is the semicircular law and its probability density function is
	$$
	F(\mathrm{d}u) = \frac{\sqrt{4 - u^{2}}}{2\pi}, \quad \forall \, u \in [-2, 2].
	$$
\end{lemma}
Under following conditions (1)-(3) on the moments of the
entries $X_{ij}$ of $X_n = \sqrt{n}W_n$, Wang and Yao (\citeyearNP{Wang2021b}) proved the empirical process $ G_n(f(u)) $ converges weakly to $ G(f(u)) $, where $ G(f(u)) $ is Gaussian process, see Lemma~\ref{lemma2}.
\begin{enumerate}
	\item[(1)] For $ 1 \leq i \leq n $, $ \mathbb{E}(|W_{i,i}|^{2}) = \dfrac{\sigma^{2}}{n} $, and for $ 1 \leq i < j \leq n $, we have $ \mathbb{E}(|W_{i,j}|^{2}) = \dfrac{1}{n} $.
	\item[(2)] $ \displaystyle\lim_{n\to\infty}\sum_{i,j}\mathbb{E}|W_{i,j}|^{4} = L $.
	\item[(3)] The random variables $ \sqrt{n}W_{ij} $ are bounded in any $ L^{p} $ space ($ p \geq 1 $), uniformly in $ n, i, j $.
\end{enumerate}
\begin{lemma}\label{lemma2}
(Theorem 2.1 in Wang and Yao (\citeyearNP{Wang2021b}))
	If conditions (1)--(3) are satisfied, then the spectral empirical process $ \{G_n(f), f \in \mathcal{A} \} $ converges to a Gaussian process $ G := \{G(f): f \in \mathcal{A} \} $ weakly in finite dimension, where $ \mathcal{A} $ represents the set of analytic functions. The mean function is given by:
	$$
	\mathbb{E}[G(f)] = \frac{f(2) + f(-2)}{4} - \frac{1}{2}\tau_0(f) + (\sigma^2 - 2)\tau_2(f) + (L - 3)\tau_4(f).
	$$
	The covariance of $ G , \operatorname{Cov}(f, g)$ is given by:
	$$
	\mathbb{E}\Bigl[\bigl(G(f)-\mathbb{E}[G(f)]\bigr)\bigl(G(g)-\mathbb{E}[G(g)]\bigr)\Bigr] \\ = \frac{1}{4\pi^{2}}\int_{-2}^{2}\!\!\int_{-2}^{2} f^{\prime}(x) g^{\prime}(y)V(x,y)  dx  dy,
	$$
	where
	\begin{align*}
		V(x,y) &= \left(\sigma^{2} - 2 + \frac{L - 3}{2} xy\right)\sqrt{(4 - x^{2})(4 - y^{2})} \\
		&\quad + 2\log\left(\frac{4 - xy + \sqrt{(4 - x^{2})(4 - y^{2})}}{4 - xy - \sqrt{(4 - x^{2})(4 - y^{2})}}\right), \\
		\tau_{l}(f) &= \frac{1}{2\pi}\int_{-\infty}^{\infty} f(2\cos\theta)\cos(l\theta)  d\theta. \tag{A2}\label{A2}
	\end{align*}
	$\tau_{l}(f)$ is the Chebyshev coefficient.
\end{lemma}
We now prove Theorem \ref{thm:1}. It suffices to establish that $ X = \sqrt{n} \tilde{A} $ satisfies conditions (1)--(3).
\noindent For Condition (1), we have
$$
\mathbb{E}\left\{ |X_{ij}|^{2} \right\} = n \mathbb{E} \left\{ |\tilde{A}_{ij}|^{2} \right\} = 1, \quad \text{for all } 1 \leq i < j \leq n.
$$
\noindent For Condition (2), we have
$$
\mathbb{E}\left\{ |X_{ij}|^{4} \right\} = n^{2} \mathbb{E} \left\{ |\tilde{A}_{ij}|^{4} \right\} = O(1), \quad \text{then } L = O(1).
$$
\noindent For Condition (3), we have
\begin{align*}
	&\frac{1}{\eta^{4} n^{2}} \sum_{i,j} \mathbb{E} \left\{ |X_{ij}|^{4} \mathbb{I} \left[ |X_{ij}| \geq \eta \sqrt{n} \right] \right\} \\
	&\quad \leq \frac{1}{\eta^{4} n^{2}} \sum_{i,j} \mathbb{E} \left\{ \frac{|X_{ij}|^{6}}{|X_{ij}|^{2}} \mathbb{I} \left[ |X_{ij}| \geq \eta \sqrt{n} \right] \right\} \\
	&\quad \leq \frac{C}{\eta^{6} n^{3}} \sum_{i,j} \mathbb{P} \left\{ |X_{ij}| \geq \eta \sqrt{n} \right\} \\
	&\quad \leq \frac{C}{\eta^{6} n} = o(1),
\end{align*}
where $\eta>0$ and the constant $ C $ is an upper bounds for $ \mathbb{E} \left\{ |X_{ij}|^{6} \right\} $.

Let $ f(x) = (x^6+x^5-6x^4-4x^3+9x^2+2x) \in \mathbb{F} $, we have
$$
\begin{aligned}
	\mathcal{G}_{n}(f) &= n\int_{-\infty}^{\infty} f(x) \, d\left[F_{n}(x) - F(x)\right] \\
	&= n\int_{-\infty}^{\infty} \left[x^{6}+x^{5}-6x^{4}-4x^{3}+9x^{2}+2x\right] dF_{n}(x) \\
	&\quad -n\int_{-\infty}^{\infty} \left[x^{6}+x^{5}-6x^{4}-4x^{3}+9x^{2}+2x\right] dF(x) \\
	&= \sum_{i=1}^{n} \left[\lambda_{i}^{6}+\lambda_{i}^{5}-6\lambda_{i}^{4}-4\lambda_{i}^{3}+9\lambda_{i}^{2}+2\lambda_{i}\right] - 2n \\
	&= \operatorname{tr} \left( \tilde{A}^{6} + \tilde{A}^{5} - 6\tilde{A}^{4} - 4\tilde{A}^{3} + 9\tilde{A}^{2} + 2\tilde{A} \right) - 2n
\end{aligned}
$$
where $ \lambda_{i}$ ($i = 1,\ldots,n$) are the eigenvalues of $ \tilde{A} $.\par
Then, by Lemma~\ref{lemma2}, we obtain that:
$$ \mathbb{E}\left( \mathcal{G}\left(x^6+x^5-6x^4-4x^3+9x^2+2x\right) \right) = 1,$$
$$
{Var}\left( \mathcal{G}\left( x^6+x^5-6x^4-4x^3+9x^2+2x\right) \right) = 28.
$$
This completes the proof of Theorem 1.
\section{Proof of Theorem 2}\label{AppendixB}
\label{sec:Appendix B}
Theorem \ref{thm:2} is proved by constructing intermediate matrices $A^{\prime}$ and $A^{\prime\prime}$, and a remainder matrix $\Omega$ (whose order is bounded by assumptions), which together facilitate the estimation of the order of difference between $\widehat{A}$ and $\tilde{A}$. The detailed proof are as follow.\par
We define $ A' $ and $ A'' $ as follow:
$$
A_{ij}^{\prime} =
\begin{cases}
	\dfrac{A_{ij} - \widehat{P}_{ij}}{\sqrt{n P_{ij} (1 - P_{ij})}}, & i \neq j, \\
	0, & i = j.
\end{cases},
A_{ij}^{\prime\prime} =
\begin{cases}
	\dfrac{A_{ij} - \widehat{P}_{ij}}{\sqrt{n P_{ij} (1 - P_{ij})}}, & i \neq j, \\
	\dfrac{P_{ij} - \widehat{P}_{ij}}{\sqrt{n P_{ij} (1 - P_{ij})}}, & i = j.
\end{cases}
$$
It is assumed that $ \Omega_{ij} = \dfrac{P_{ij} - \widehat{P}_{ij}}{\sqrt{n P_{ij} (1 - P_{ij})}} $,
which subsequently yields $ A'' = \tilde{A} + \Omega $ and $ A'' = A' + \operatorname{diag}(\Omega) $. \par
First, we conduct an analysis of the order difference between the LSS corresponding to $\widehat{A}$ and $A^{\prime}$. By the Chernoff bound, we can obtain that:
\begin{equation}
	\sqrt{P_{ij}\left(1-P_{ij}\right)}
	= \sqrt{\widehat{P}_{ij}\left(1-\widehat{P}_{ij}\right)}
	\left(1 + o_{p}\left(\frac{K \log n}{n}\right)\right).
	\tag{B1}
\end{equation}
Moreover, $ \widehat{A}_{ij} = \sqrt{\dfrac{n P_{ij}(1-\widehat{P}_{ij})}{n\widehat{P}_{ij}(1-\widehat{P}_{ij})}} A^{\prime}_{ij} $, then we can obtain that:
\begin{equation}
	\widehat{A} = \left(1 + o_{p}\left(\frac{K \log n}{n}\right)\right) A^{\prime}.\tag{B2}
\end{equation}
For convenience, we define:
\begin{equation*}
	\begin{aligned}
		\widehat{u}&= \widehat{A}^{6}+\widehat{A}^{5}-6\widehat{A}^{4}-4\widehat{A}^{3}+9\widehat{A}^{2}+2\widehat{A},\\
		\tilde{u}&=\tilde{A}^{6}+\tilde{A}^{5}-6\tilde{A}^{4}-4\tilde{A}^{3}+9\tilde{A}^{2}+2\tilde{A},\\
		u^{\prime}&=A^{\prime 6}+A^{\prime 5}-6A^{\prime 4}-4A^{\prime 3}+9A^{\prime 2}+2A^{\prime},\\
		u^{\prime\prime}&=A^{\prime\prime 6}+A^{\prime\prime 5}-6A^{\prime\prime 4}-4A^{\prime\prime 3}+9A^{\prime\prime 2}+2A^{\prime\prime}.
		\end{aligned}
\end{equation*}
Therefore, we have,
\begin{equation}
	\widehat{u}= \left(1 + o_{p}\left(\frac{K \log n}{n}\right)\right)
	(u^{\prime}).\tag{B3}
\end{equation}
It is simple to verify that
\begin{equation}
	\mathrm{tr}(\widehat{u})
	= \left(1 + o_{p}\left(\frac{K \log n}{n}\right)\right)
	\mathrm{tr}\left(u^{\prime}\right) \tag{B4}\label{B4}
\end{equation}\par
Second, we analyze the difference in orders between the LSS corresponding to $A''$ and $A'$.
\begin{equation*}
	\begin{aligned}
		\operatorname{tr}(A''^{6} - A'^{6})
		&= o_{p}\left( \frac{K \log n}{n^{3/2}} \right) \operatorname{tr}(A'^{5})
		+ o_{p}\left( \frac{(K \log n)^{2}}{n^{3}} \right) \operatorname{tr}(A'^{4}) \\
		&\quad + o_{p}\left( \frac{(K \log n)^{3}}{n^{9/2}} \right) \operatorname{tr}(A'^{3})
		+ o_{p}\left( \frac{(K \log n)^{4}}{n^{6}} \right) \operatorname{tr}(A'^{2}) \\
		&\quad + o_{p}\left( \frac{(K \log n)^{5}}{n^{15/2}} \right) \operatorname{tr}(A')
		+ o_{p}\left( \frac{(K \log n)^{6}}{n^{9}} \right) \operatorname{tr}(I_{n}),
	\end{aligned} \label{B5}\tag{B5}
\end{equation*}
where $I_{n}$ is the $n \times n$ identify matrix.
Since $\max_{i,j} |P_{ij} - \widehat{P}_{ij}| = o_{p}\left( \frac{K \log n}{n} \right)$ and $\Omega_{ij} = o_{p}\left( \frac{K \log n}{n^{3/2}} \right)$ can be directly obtained from Assumptions 1 and 2, the above equation holds. \par
$\xi^{\top} = (\xi_{1}, \ldots, \xi_{n})$ and $\sigma_{1}, \ldots, \sigma_{n}$ are defined as the eigenvectors and eigenvalues of $A'$, respectively. Due to $\operatorname{tr}(A') = 0$ and $\operatorname{tr}(I_{n}) = n$, through expansion, it is shown that $\operatorname{tr}(A'^{m})$  is $O(n)$.
\begin{equation*}
	\operatorname{tr}(A'^{m}) = \operatorname{tr}(\xi^{\top} \sigma^{m} \xi)
	= \sum_{i} \sigma_{i}^{m} \leq n \sigma_{\max}^{m} = O_{p}(n), \quad
	m = 2,3,4,5,
\end{equation*}
where $\sigma_{\max} = \max_{i} |\sigma_{i}|$.\\
Then, by \ref{B5}, we have,
\begin{equation}
	\operatorname{tr}\left(A^{\prime\prime 6}-A^{\prime 6}\right)=o_{p}\left(\frac{K \log n}{n^{1/2}}\right). \label{B6}\tag{B6}
\end{equation}
When $m=2,3,4,5$, we have
\begin{equation}
	\operatorname{tr}\left(A^{\prime\prime 5}-A^{\prime 5}\right)=o_{p}\left(\frac{K \log n}{n^{1/2}}\right),  \tag{B7}
\end{equation}
\begin{equation}
	\operatorname{tr}\left(A^{\prime\prime 4}-A^{\prime 4}\right)=o_{p}\left(\frac{K \log n}{n^{1/2}}\right),  \tag{B8}
\end{equation}
\begin{equation}
	\operatorname{tr}\left(A^{\prime\prime 3}-A^{\prime 3}\right)=o_{p}\left(\frac{K \log n}{n^{1/2}}\right), \tag{B9}
\end{equation}
\begin{equation}
	\operatorname{tr}\left(A^{\prime\prime 2}-A^{\prime 2}\right)=o_{p}\left(\frac{(K \log n)^{2}}{n^{2}}\right). \label{B10}\tag{B10}
\end{equation}
Then, by \ref{B6}-\ref{B10}, we can obtain that:
\begin{equation}
	\begin{aligned}
		& \operatorname{tr}(u^{\prime\prime}) - \operatorname{tr}(u^{\prime}) \\
		= & \operatorname{tr}\left(A^{\prime\prime 6}-A^{\prime 6}\right)+\operatorname{tr}\left(A^{\prime\prime 5}-A^{\prime 5}\right) - 6\operatorname{tr}\left(A^{\prime\prime 4}-A^{\prime 4}\right) -4\operatorname{tr}\left(A^{\prime\prime 3}-A^{\prime 3}\right)\\
		&+ 9\operatorname{tr}\left(A^{\prime\prime 2}-A^{\prime 2}\right)+2\operatorname{tr}\left(A^{\prime\prime}-A^{\prime}\right) \\
		= & o_{p}\left(\frac{K \log n}{n^{1/2}}\right).
	\end{aligned} \tag{B11}\label{B11}
\end{equation}\par
Third, we can directly derive the order difference between the LSS corresponding to $A^{\prime\prime}$ and $\tilde{A}$ as follows.
\begin{equation}
	\begin{aligned}
		\operatorname{tr}\left(A^{\prime\prime 6}-\tilde{A}^{6}\right)
		& = o_{p}\left(\frac{K \log n}{n^{3/2}}\right) \operatorname{tr}\left(\tilde{A}^{5} J_{n}\right)
		+ o_{p}\left(\frac{(K \log n)^{2}}{n^{3}}\right) \operatorname{tr}\left(\tilde{A}^{4} J_{n}^{2}\right) \\
		& + o_{p}\left(\frac{(K \log n)^{3}}{n^{9/2}}\right) \operatorname{tr}\left(\tilde{A}^{3} J_{n}^{3}\right)
		+ o_{p}\left(\frac{(K \log n)^{4}}{n^{6}}\right) \operatorname{tr}\left(\tilde{A}^{2} J_{n}^{4}\right) \\
		& + o_{p}\left(\frac{(K \log n)^{5}}{n^{15/2}}\right) \operatorname{tr}\left(\tilde{A} J_{n}^{5}\right)
		+ o_{p}\left(\frac{(K \log n)^{6}}{n^{9}}\right) \operatorname{tr}\left(J_{n}^{6}\right).
	\end{aligned} \tag{B12}
\end{equation}
where $J_{n}$ is the $n \times n$ all ones matrix.
Since $J_{n}^{d} = n^{d-1}J_{n}$, $d=1,2,\ldots$ and $\operatorname{tr}\left(J_{n}\right) = n$ holds, it naturally follows that:
\begin{equation}
	\begin{aligned}
		\operatorname{tr}\left(A^{\prime\prime 6}-\tilde{A}^{6}\right)
		& = o_{p}\left(\frac{K \log n}{n^{3/2}}\right) \operatorname{tr}\left(\tilde{A}^{5} J_{n}\right)
		+ o_{p}\left(\frac{(K \log n)^{2}}{n^{2}}\right) \operatorname{tr}\left(\tilde{A}^{4} J_{n}\right) \\
		& + o_{p}\left(\frac{(K \log n)^{3}}{n^{5/2}}\right) \operatorname{tr}\left(\tilde{A}^{3} J_{n}\right)
		+ o_{p}\left(\frac{(K \log n)^{4}}{n^{3}}\right) \operatorname{tr}\left(\tilde{A}^{2} J_{n}\right) \\
		& + o_{p}\left(\frac{(K \log n)^{5}}{n^{7/2}}\right) \operatorname{tr}\left(\tilde{A} J_{n}\right)
		+ o_{p}\left(\frac{(K \log n)^{6}}{n^{4}}\right) \operatorname{tr}\left(J_{n}\right).
	\end{aligned} \label{B13}\tag{B13}
\end{equation}
Then,
\begin{equation}
	\begin{split}
		\operatorname{tr}\left(\tilde{A}^{m} J_{n}\right)&=\operatorname{tr}\left(\tilde{A}^{m} \mathbf{1}_{n} \mathbf{1}_{n}^{T}\right)=\operatorname{tr}\left(\mathbf{1}_{n}^{T} \tilde{A}^{m} \mathbf{1}_{n}\right) \\
		&\leq n \lambda_{\max}\left(\tilde{A}^{m}\right)=O_{p}(n),  \quad m=1,2,3,4,5.
	\end{split}\label{B14}\tag{B14}
\end{equation}
where $\mathbf{1}_{n}$ is the $n$ dimensional vector of ones and $\lambda_{\max}\left(\tilde{A}^{m}\right)$ is the maximum eigenvalue of $\tilde{A}^{m}$. Therefore, by \ref{B13} and \ref{B14}, we can obtain that:
\begin{equation}
	\operatorname{tr}\left(A^{\prime\prime 6}-\tilde{A}^{6}\right)=o_{p}\left(\frac{K \log n}{n^{\frac{1}{2}}}\right).
	\tag{B15}\label{B15}
\end{equation}
When $m=2,3,4,5$, we have,
\begin{equation}
	\operatorname{tr}\left(A^{\prime\prime 5}-\tilde{A}^{5}\right)=o_{p}\left(\frac{K \log n}{n^{\frac{1}{2}}}\right), \tag{B16}
\end{equation}
\begin{equation}
	\operatorname{tr}\left(A^{\prime\prime 4}-\tilde{A}^{4}\right)=o_{p}\left(\frac{K \log n}{n^{\frac{1}{2}}}\right), \tag{B17}
\end{equation}
\begin{equation}
	\operatorname{tr}\left(A^{\prime\prime 3}-\tilde{A}^{3}\right)=o_{p}\left(\frac{K \log n}{n^{\frac{1}{2}}}\right), \tag{B18}
\end{equation}
\begin{equation}
	\operatorname{tr}\left(A^{\prime\prime 2}-\tilde{A}^{2}\right)=o_{p}\left(\frac{K \log n}{n^{\frac{1}{2}}}\right).
	\tag{B19}\label{B19}
\end{equation}
Then, by \ref{B15}-\ref{B19}, we can obtain that:
\begin{equation}
	\begin{aligned}
		& \operatorname{tr}(u^{\prime\prime})-\operatorname{tr}(\tilde{u}) \\
		= &\ \operatorname{tr}\left(A^{\prime\prime 6}-\tilde{A}^{6}\right)+\operatorname{tr}\left(A^{\prime\prime 5}-\tilde{A}^{5}\right)-6\operatorname{tr}\left(A^{\prime\prime 4}-\tilde{A}^{4}\right)
		-4\operatorname{tr}\left(A^{\prime\prime 3}-\tilde{A}^{3}\right)\\
		&+9\operatorname{tr}\left(A^{\prime\prime 2}-\tilde{A}^{2}\right)+2\operatorname{tr}\left(A^{\prime\prime}-\tilde{A}\right) \\
		= &\ o_{p}\left(\frac{K \log n}{n^{\frac{1}{2}}}\right).
	\end{aligned}\tag{B20}\label{B20}
\end{equation}\par
Fourth, combining \ref{B11} and \ref{B20}, we can directly derive the order difference between the LSS corresponding to $A^{\prime}$ and $\tilde{A}$ as follows.
\begin{equation}
	\operatorname{tr}(u^{\prime})
	= \operatorname{tr}(\tilde{u})
	+ o_{p}\left(\frac{K \log n}{n^{1/2}}\right)
	\tag{B21}\label{B21}
\end{equation}\par
Finally, combining \ref{B4} and \ref{B21}, we can obtain that:
\begin{equation}
	\begin{split}
		\mathrm{tr}(\widehat{u})
		= \left(1 + o_{p}\left(\frac{K \log n}{n}\right)\right) *\left[ \mathrm{tr}(\tilde{u})
		+ o_{p}\left(\frac{K \log n}{n^{1/2}}\right) \right].
	\end{split}\tag{B22}
\end{equation}
This completes the proof of Theorem 2.
\section{Proof of Theorem 3}\label{AppendixC}
\label{sec:Appendix C}
In fact, since the degree parameter does not involve the order of n, Theorem \ref{thm:3} can be directly derived by applying the same proof technique presented in Appendix B.
\end{appendix}

\section*{Acknowledgements}
\section*{Declarations}

\begin{itemize}

\item Funding. This research received no external funding.

\item Conflict of interest/Competing interests (check journal-specific guidelines for which heading to use). The authors declare no conflict of interest.

\item Ethics approval and consent to participate. Not applicable.

\item Consent for publication.

\item Data availability. The data used in this study are all from publicly available datasets. See the corresponding references for details.

\item Author contribution. Conceptualization, H.H., J.H. and Z.B.; methodology, H.H and J.H.; software, H.H.;writing-original draft preparation, H.H.; writing-review and editing, H.H.;visualization, H.H.. All authors have read and agreed to the published version of the manuscript.

\end{itemize}

\bibliography{references}
\end{document}